\documentclass[pdflatex,sn-mathphys-num]{sn-jnl}

\usepackage{graphicx}%
\usepackage{multirow}%
\usepackage{amsmath,amssymb,amsfonts}%
\usepackage{amsthm}%
\usepackage{mathrsfs}%
\usepackage[title]{appendix}%
\usepackage{xcolor}%
\usepackage{textcomp}%
\usepackage{manyfoot}%
\usepackage{booktabs}%
\usepackage{algorithm}%
\usepackage{algorithmicx}%
\usepackage{algpseudocode}%
\usepackage{listings}%

\theoremstyle{thmstyleone}%
\newtheorem{theorem}{Theorem}
\newtheorem{proposition}[theorem]{Proposition}%

\theoremstyle{thmstyletwo}%
\newtheorem{corollary}{Corollary}%

\theoremstyle{thmstylethree}%
\newtheorem{definition}{Definition}%

\newcommand{\ignore}[1]{}
\DeclareMathOperator{\tr}{tr}
\newcommand{\mathR}{\mathbb{R}}
\DeclareMathOperator{\offdiag}{offdiag}
\newcommand{\E}{\ensuremath{\mathbb{E}}}
\newcommand{\V}{\ensuremath{\mathbb{V}}}
\newcommand{\hutch}{\text{hutch}}
\newcommand{\accP}{\widehat{P}}

\newcommand{\revision}[1]{{#1}}

\begin{document}

\title[Stochastic Multilevel Trace Estimation for the Kirchhoff Index]{Stochastic Multilevel Trace Estimation for the Kirchhoff Index}

\author[1]{\fnm{Lea S.} \sur{Henke}}\email{lea.henke@uni-wuppertal.de}

\author*[1]{\fnm{Andreas} \sur{Frommer}}\email{frommer@uni-wuppertal.de}

\author[1]{\fnm{Karsten} \sur{Kahl}}\email{kkahl@uni-wuppertal.de}

\author[2]{\fnm{Jacob B.} \sur{Schroder}}\email{jbschroder@unm.edu}

\affil*[1]{\orgdiv{School of Mathematics and Natural Science}, \orgname{University of Wuppertal}, \orgaddress{\street{Gaußstraße 20}, \city{Wuppertal}, \postcode{42119}, \country{Germany}}}

\affil[2]{\orgdiv{Department of Mathematics and Statistics}, \orgname{University of New Mexico}, \orgaddress{\street{1 University of New Mexico, MSC01 1115}, \city{Albuquerque}, \postcode{87131}, \state{NM}, \country{USA}}}


\abstract{
    The Kirchhoff index is a graph invariant that quantifies the connectedness of a network and finds applications in areas such as transportation, power grids, and social network analysis \cite{KirchhoffIndex}.
    Its computation requires evaluating the trace of the Moore-Penrose pseudoinverse of a graph Laplacian.
	The computational cost of an explicit calculation scales up to cubically with the number of nodes, making it infeasible for large graphs.
	We investigate stochastic trace estimation methods to approximate the Kirchhoff index, achieving a balance between accuracy and computational cost.
	The Hutchinson estimator \cite{Hutchinson}, when combined with efficient linear solvers such as Lean Algebraic Multigrid \cite{LAMG_Report}, can substantially reduce computational demand .
	To further reduce variance and cost, we explore multilevel trace estimators derived from multilevel Monte Carlo techniques \cite{MultilevelTraceEstimation}. 
    Two different, novel strategies for defining estimator levels when computing the Kirchhoff index are developed: truncated solvers and the multilevel exploitation of algebraic multigrid hierarchies.
    The performance of the estimators is evaluated on a diverse set of synthetic and real-world graphs representing various structures and sizes.
    The multilevel approach achieves a significant cost reduction for graphs such as large three-dimensional Delaunay triangulations.
    The numerical experiments highlight the strong dependence of estimator efficiency on the graph structure.
    }

\keywords{Kirchhoff index, trace estimation, Hutchinson's method, multilevel Monte Carlo, Lean Algebraic Multigrid}

\maketitle

\section{The Kirchhoff Index}\label{kirchhoff:sec}

    Graphs are commonly used models for networks arising in various applications such as electric circuits \cite{KirchhoffResistiveDistance}, molecular structures \cite{KirchhoffCluster}, interactions in social groups \cite{social} and recommender systems \cite{KirchhoffCentrality}.
    An important aspect in the analysis of such networks is to quantify their connectedness.    
    Connectedness relates directly to robustness, a topic of great interest in the design of transportation networks, power grids, and numerous other fields; see \cite{Robustness}.
    A measure of connectedness, such as the Kirchhoff index, allows one to assess the importance of an individual connection within the network by comparing the network connectedness with that connection against the network when that connection has been removed or reduced \cite{KirchhoffCentrality}. 
        
    Let the network be modeled by the undirected graph $G = (\mathcal{V},\mathcal{E})$ with $n$ nodes $\mathcal{V} = \{1, \dots, n\}$ and edges $\mathcal{E} \subseteq \mathcal{V} \times \mathcal{V}$ representing the connections. The edges are assigned weights given by the positive weight function $\omega: \mathcal{E} \rightarrow \mathbb{R}^+$. An unweighted graph satisfies $\omega \equiv 1$. 
    
    An early measure of connectedness, the \textit{Wiener index}, was introduced in \cite{Wiener} to characterize the structure of alkane molecules. It is defined as the sum over all pairwise distances between nodes.
    Later, Klein and Randi\'c in   \cite{KirchhoffResistiveDistance} 
    proposed a more sophisticated measure of connectedness, again in connection with molecular analysis. Their \textit{Kirchhoff index} \cite{KirchhoffResistiveDistance} is motivated by the effective resistance in electrical networks. 
    In contrast to the Wiener index, it takes all possible paths between two nodes into account, not just the one with shortest distance.
    
    To obtain the Kirchhoff index we assign an electrical resistance $1/\omega(i,j)$ to each edge $(i,j)$ of $G$. In the resulting electrical network, the current induced by an electrical potential between any two nodes is inversely proportional to the effective resistance between these two nodes. The effective resistance between two nodes can be computed from the resistances assigned to each edge using the Kirchhoff circuit laws. The Kirchhoff index is then $n$ times the sum of the effective resistances $r_{k\ell}$ between all pairs of nodes $(k,\ell) \in \mathcal{E}$. The effective resistances are small if the electrical network is highly connected, so the smaller the Kirchhoff index, the higher the connectedness of the graph. 
    To express the Kirchhoff index in closed form, let $L = (l_{ij})$ be the Laplacian of $G$, i.e.,\
    \begin{align*}
        l_{ij} =  \left\{\begin{array}{cl} 
          \sum_{j: (i,j) \in \mathcal{E}} \omega(i,j)    &\text{if } i=j, \\
            - \omega(i,j) &\text{if }  (i,j) \in \mathcal{E}, \\
            0 &\text{otherwise.} \end{array}\right.
    \end{align*}
    Then the Kirchhoff index $k(G)$ satisfies (see \cite{KirchhoffResistiveDistance})
   \begin{align}
        \label{eq: Kirchhoff Index Derivation}
        k(G) = \sum_{ \genfrac{}{}{0pt}{2}{k,\ell \in \mathcal{V}}{k<\ell}} r_{k\ell}  = n \cdot \tr(L^\dagger),
    \end{align} 
    where $L^\dagger$ denotes the Moore-Penrose pseudoinverse of $L$ and $\tr$ is the trace. The graph Laplacian $L$ is known to be positive semidefinite, with the vector $(1,\ldots,1)^T$ lying in the null space of $L$. 
    From now on, we will assume that $G$ is connected, meaning that the null space of $L$ has a dimension 1.
    If $G$ had more than one connected component, we could just treat each component separately. 

    Obtaining the diagonal entries of $L^\dagger$ explicitly is usually unfeasible for larger numbers of nodes $n$ due to the high computational cost.  Even if we exploit the sparsity of $L$ in a factorization or inversion procedure adapted to the singularity of $L$, the cost will usually scale at least proportionally to $n^2$. 
    Given this high cost for the explicit computation, stochastic estimators for the trace have become the methods of choice. In this paper we develop  variance reduction techniques which make stochastic estimation more efficient. 

    The rest of our paper is organized as follows: In Section~\ref{Ldagger:sec} we review the lean algebraic multigrid method LAMG as a particularly efficient method for computing $L^\dagger x$ for a given vector $x$. In Section~\ref{stochastic_estimation:sec} we recall the Hutchinson estimator as a Monte Carlo method to estimate the trace stochastically and then present two new ways of obtaining more efficient \textit{multilevel} Monte Carlo modifications of the Hutchinson estimator using the LAMG multigrid method. We finally report the results of several numerical experiments in Section \ref{experiments:sec}. The experiments illustrate the efficiency gains of the multilevel Monte Carlo approaches. 
    We conclude with a summary of our findings in Section~\ref{conclusions:sec}.

\section{Computing $L^\dagger x$} \label{Ldagger:sec}

The stochastic trace estimators to be considered in Section~\ref{stochastic_estimation:sec} avoid the costly explicit computation of $L^\dagger$ at the price of having to
evaluate $L^\dagger x$ for a number of random vectors $x$. In this section we discuss methods for doing so with a focus on the Lean Algebraic Multigrid (LAMG) method. 

Since we assume the graph to be connected, the null space $\mathcal{N}(L)$ of $L$ is one-dimensional and spanned by the constant vector $e=(1,\ldots,1)^T$ \cite{MatrixAnalysis}. Since $L$ is symmetric, we have $\mathR^n = \mathcal{N}(L) \oplus_\perp \mathcal{R}(L)$, where $\mathcal{R}(L)$ is the range of $L$ \cite{Golub2013}. With $\Pi$ denoting the orthogonal projection on $\mathcal{R}(L)$, i.e.,\ $\Pi = I - \tfrac{1}{n}ee^T$ this implies that for any $x \in \mathR^n$ the vector $L^\dagger x$ is given by the solution $y$ of the consistent linear system $Ly = \Pi x$ which is orthogonal to $\mathcal{N}(L)$, i.e.,
\begin{equation} \label{characterization_Moore_penrose:eq}
y = L^\dagger x \Longleftrightarrow Ly = \Pi x, \mbox{ where } e^Ty = 0. 
\end{equation}

\subsection{Direct factorization and Gauss-Seidel} \label{direct:subsec}
We first present two standard approaches.  They will later appear in the LAMG method for the coarsest level solves.
The first approach uses an augmented system according to the following proposition. 
 
 \begin{proposition} \label{direct_factorization:prop}
 Assume that the graph $G$ is connected and let $L \in \mathR^{n \times n}$ be its Laplacian.
 Define the augmented matrix 
 \begin{equation} \label{augmented_Laplace:eq}
 \widehat{L} = \begin{bmatrix} L & e \\
 e^T & 0  
 \end{bmatrix}.
 \end{equation}
 Then $\widehat{L}$ is non-singular and 
 \begin{align}
    \label{augmented:eq}
      L^\dagger x = w  \; \text{ if } \; \widehat{w} = \begin{bmatrix} w \\ w_{n+1} \end{bmatrix} \text{ satisfies } \;
  \widehat{L} \widehat{w} = \widehat{x} = \begin{bmatrix} \Pi x  \\ 0 \end{bmatrix}.
 \end{align}

 \end{proposition}
\begin{proof}

Assume that for $\widehat{y} = \left[\begin{smallmatrix} y \\ y_{n+1} \end{smallmatrix}\right]$ we have $\widehat L \widehat y = 0$. Then $Ly + y_{n+1}e = 0$. Since $L$ maps into $\mathcal{N}^\perp$, this implies $Ly = 0$ and $y_{n+1} = 0$ and 
thus, in particular, $y = \alpha e, \alpha \in \mathR$. Since the last equation in $\widehat L \widehat y = 0$ reads $e^Ty = 0$, this gives $\alpha = 0$ and we have shown that $\widehat{L}$ is non-singular. 
Now, if $\widehat{L}\widehat{w} = \widehat{x}$, then $e^Tw = 0$, i.e.,\ $w \in \mathcal{N}^\perp$, and $Lw +w_{n+1}e = \Pi x \in \mathcal{N}^\perp$. This implies $w_{n+1} = 0$ and $Lw = \Pi x$, which gives $w = L^\dagger x$ according to \eqref{characterization_Moore_penrose:eq}.
\end{proof}

 Proposition~\ref{direct_factorization:prop} suggests to perform a sparse $LDL^T$ factorization of $\widehat{L}$; see, e.g., the MA57 routine of the HSL library \cite{HSL}, and then solve the linear system \eqref{augmented:eq} via forward and backward substitution. Usually, however, this results in a high computational cost, since the factorization of the augmented system has a cost which is more than linear in $n$ and can reach up to $\mathcal{O}(n^3)$, depending on the sparsity pattern of the graph. 

A second standard approach is to perform Gauss-Seidel iterations. With $-U$ denoting the strictly upper triangular part and $D$ the diagonal part of the graph Laplacian $L$, and $x$ a right-hand side, the Gauss-Seidel iteration produces iterates $y^{(m)}$ via
\begin{equation} \label{Gauss_Seidel_iteration:eq}
(D-U^T)y^{(m+1)} = Uy^{(m)} + x, \enspace m=0,1,\ldots
\end{equation}
where $y^{(0)}$ is an arbitrary starting vector. 

Note that the Gauss-Seidel iterates are always defined, since we assume that the graph $G$ is connected, so that the diagonal of the Laplacian $L$ has no zero entries, which implies that the lower triangular part $D-U^T$ of $L$ is non-singular. 

\begin{proposition} \label{Gauss-Seidel:prop}
Assume that the graph $G$ is connected and let $L \in \mathR^{n \times n}$ be its Laplacian. Let $x \in \mathR^n$ be an arbitrary vector and consider the iterates of the Gauss-Seidel iteration \eqref{Gauss_Seidel_iteration:eq} with the right-hand side $x$ replaced by $\Pi x$. Then the iterates $y^{(m)}$ satisfy
\[
\lim_{m \to \infty} y^{(m)} = y \text{ with } Ly = \Pi x \text{ and } e^Ty = e^Ty^{(0)}. 
\]
In particular, $\lim_{m \to \infty} \Pi y^{(m)} = L^\dagger x$.
\end{proposition}
\begin{proof} The convergence result for the iterates $y^{(m)}$  is a special case of a more general, classical result on the convergence of Gauss-Seidel for consistent linear systems with a symmetric positive semi-definite matrix; see \cite{Keller65,Weissinger53}. The fact that 
$\lim_{m \to \infty} \Pi y^{(m)} = L^\dagger x$ then follows from \eqref{characterization_Moore_penrose:eq}.
\end{proof}

The computational cost, measured in number of arithmetic operations,
of one Gauss–Seidel iteration is essentially the same as that of one matrix–vector multiplication with $L$. 
Gauss-Seidel is thus an efficient way to compute $L^\dagger x$ if its convergence is fast. Whether this is the case depends on the spectral properties of $L$.
The convergence is typically much slower than that of the Lean Algebraic Multigrid method, which we will present next.

\subsection{Lean Algebraic Multigrid (LAMG)} \label{LAMG:subsec}
 
A much smaller computational cost than that of the two standard approaches discussed so far is usually achieved with the Lean Algebraic Multigrid (LAMG) method of \cite{LAMG_Report}.
Moreover, the operator hierarchy built within LAMG allows for its use in a multilevel Monte Carlo approach, as we will see in Section~\ref{stochastic_estimation:sec}. The purpose of this section is to describe the inner workings of LAMG to the extent that is necessary to explain its use in the multilevel Monte Carlo methods.  

\subsubsection{LAMG: Setup Phase}

LAMG is an algebraic multigrid method designed for Moore-Penrose pseudoinverses of graph Laplacians, not for more general matrices. It is this focus which makes the method so efficient. LAMG consists of an adaptive, aggregation-based, randomized setup phase which establishes levels $k = 1,\ldots,K$. For each level, it recursively obtains a prolongation operator $P_k: \mathR^{n_{k+1}} \to \mathR^{n_k}$ and a coarsened graph Laplacian $L_{k+1} = P_k^* L_k P_k$ with $L_1 = L$, the Laplacian of the original graph. The dimensions $n_k$ are monotonically decreasing, hence the terminology of ``coarser'' levels as $k$ increases. 

To keep the graph Laplacians as sparse as possible, the prolongation operators are chosen to resemble a piecewise-constant interpolation. The graph Laplacian of the next coarser level belongs to a graph that is obtained from that of the current level by either aggregating a node with some of its direct neighbors into one new node (aggregation step) or by eliminating nodes with a small degree and adding new edges between all their neighbors (elimination step).
The nodes that are aggregated together during the aggregation step are determined by applying a small number of \textit{smoothing iterations} to randomly selected test vectors. Two nodes $i$ and $j$ are then aggregated if the $i$th and $j$th component of the smoothed test vectors are highly correlated with regard to an affinity measure from \cite{LAMG_Report}. The smoothing iteration is the Gauss-Seidel method discussed in Section~\ref{direct:subsec}.

The coarsest level is reached when $n_K$ is small, typically around $100$, or if the Gauss-Seidel method converges quickly.
This also determines which solver is used on the coarsest level, namely a direct solve using a factorization of the augmented system (see Proposition~\ref{direct_factorization:prop}) when $n_K$ is small or the Gauss-Seidel method if it converges quickly. 

\subsubsection{LAMG: Solve Phase}

Once the setup is completed, the LAMG solver uses the computed hierarchy of operators in an iteration where Gauss-Seidel smoothing steps are alternated with coarse grid corrections.
The latter are recursively obtained as prolongations of approximations to the error corresponding to a residual resulting from the restriction to the next coarser level.
The average number of successive coarse grid corrections on level $k$ is given by the cycle index $\gamma_k$, which is chosen during the setup phase depending on the ratio of the number of edges between level $k$ and the next coarser level; see \cite[Equation (4.1)]{LAMG_Report}.
For example, if $\gamma_1 = 1.5$, this indicates that, on average, the first coarse grid recursively solves the error equation $1.5$ times; see \cite{LAMG_Report} and \cite[Sec.~6.2]{Brandt2011}.
By comparison, a classic V-cycle solves the error equation once, while a W-cycle solves it twice.

The piecewise-constant interpolation of the error $e_k = P_k e_{k-1}$ results in an inflation of the error's energy norm $||e||_L := \sqrt{e^T L e}$. This is accounted for during the coarse-grid correction by matching the error's energy to the finer level. LAMG provides an energy correction via adaptive iterative recombination.

We now evaluate the computational cost of an LAMG solve. As described for the setup, on the coarsest level either a direct solver or the Gauss-Seidel method is used to obtain $L_K^\dagger x$ for a vector $x$ on level $K$.
In the former case, the cost of forward and backward substitution is directly proportional to the number of non-zero entries in the sparse Cholesky factorization of the augmented matrix $\widehat{L}_K$ from \eqref{augmented_Laplace:eq}.  
In the latter case, a fixed number of Gauss-Seidel iterations is performed.
The number of operations per iteration is then proportional to the number of non-zero entries in $L_K$.

The overall cost of one LAMG-cycle, i.e., one iteration in the solve phase of LAMG, is given by $C_1$ from the recursion
\begin{align}
    \label{eq:costLAMG}
    C_k = (C_{k+1} + \nu_k \operatorname{nnz}(L_k) + 2 n_k ) \gamma_k \qquad  \text{ for all } 1 \leq k < K,
\end{align}
starting from the cost $C_K$ on the coarsest level.
This takes into account that on each level $k$ we perform $\gamma_k$ recursive calls, each of them  performing $\nu_k$ Gauss-Seidel iterations in the smoother, one call to the solver at the next coarser level and a pair of restriction and prolongation operators with work $n_k$ each.  
The LAMG code of \cite{lamg_code} provides an estimate for the cost of one LAMG-cycle. This estimate is computed at the end of the setup phase and normalized to the cost of one Gauss-Seidel iteration at the finest level. 
Note that the LAMG setup needs to be done only once when computing $L^\dagger x$ for several vectors $x$. The cost for the setup therefore becomes increasingly negligible as the number of vectors $N$ increases which is why we do not consider it further here.

\subsubsection{LAMG: Convergence}

At each level $k$, the smoothing iteration and the coarse-grid correction act in a complementary manner on the error $e_k$:  Representing $e_k$ as a linear combination of eigenvectors of $L_k$, smoothing substantially reduces the contribution of the eigenvectors belonging to large eigenvalues while changing those belonging to small eigenvalues very little. 
The opposite holds for the coarse grid correction. 
The combination of the two thus reduces the error substantially in \textit{all} eigenvector components. 
Accordingly, only a few iterations are needed to obtain an accurate approximation.

Denoting by $y^{(0)}, y^{(1)},\ldots$ the sequence of iterates produced by LAMG, the residual at iteration $m$ is given as $r^{(m)} = x-Ly^{(m)}$.
One iteration, obtaining $y^{(m+1)}$ from $y^{(m)}$, performs one multigrid cycle and can be expressed as
\[
y^{(m+1)} = (I-ML)y^{(m)} + Mx
\]
where $M$ is a matrix summarizing the effect of one multigrid cycle on the current residual $r^{(m)}$. Since $M$ does not depend on $x$, LAMG is a \textit{stationary} iterative method.
In principle, $M$ can be expressed explicitly using the coarser level operators, the prolongation operators and the Gauss-Seidel smoothing operators on each level. Its precise form, however, is not important in our context.

Convergence in LAMG is tracked by the reduction of the residual norm. In contrast to the error $e^{(m)} = y - y^{(m)}$, the residual $x- Ly^{(m)}$ is readily computable. The iteration is terminated once the residual norm reaches a given threshold.
In general, one has $\|e^{(m)}\| \leq \kappa_{\rm eff}(L)\|r^{(m)}\|$ where $\kappa_{\rm eff}(L)$ is the ratio of the largest and second smallest eigenvalue of $L$ which can be large. This means that, in principle, the measured norm of the residual can drastically underestimate the reduction in the actual error. However, due to the fact that LAMG is fast to converge, the effective conditioning of the preconditioned operator $ML$ is small, which means that $\kappa_{\rm eff}(L)$ can be replaced by a factor close to 1. The default threshold used in LAMG is a reduction of the residual norm by a factor of $10^{7}$ for the overall solution. Moreover, if Gauss-Seidel is used as a solver on the coarsest level, we fix the number of iterations to be the average number of iterations required to reduce the residual there by a factor of $10^{5}$. If we allowed the number of iterations on the coarsest level to vary the overall method would not be stationary and this would prevent the use of LAMG in the multilevel Monte Carlo approaches from Section~\ref{stochastic_estimation:sec}. 

\section{Stochastic Trace Estimation}\label{stochastic_estimation:sec}

Let $B \in \mathR^{n \times n}$ be a square matrix. The Girard-Hutchinson estimator \cite{Girard1989,Hutchinson} or Hutchinson estimator for short, is a stochastic method to estimate $\tr(B)$ based on evaluating the quadratic form $x^TBx$ with random vectors $x$. The following classical result from \cite{Girard1989,Hutchinson} establishes its unbiasedness and its variance. 

\begin{theorem} \label{Hutch_standard:thm} 
Let $x \in \mathR^n$ be a vector-valued random variable with i.i.d.\ components uniformly distributed in $\{-1,1\}$.
Then the expected value and the variance of the random variable $x^T B x$ satisfy
\[
\E[x^TBx] = \tr(B) \enspace \text{ and } \enspace \V[x^TBx] = \frac{1}{2} \| \offdiag(B+B^T)\|_F^2,
\]
where $\offdiag$ denotes the off-diagonal part and $\| \cdot \|_F$ is the Frobenius norm.
\end{theorem}

Random vectors with components uniformly distributed in $\{-1,1\}$ are termed {\em Rademacher} vectors. For the sake of completeness, let us mention that Theorem~\ref{Hutch_standard:thm} can be extended to complex matrices and to other i.i.d.\ random vectors, provided $\E(x_i x_j) = \delta_{ij}$ with a possible modification in the expression for the variance; see, e.g., \cite{MultilevelTraceEstimation}. 

The Frobenius norm of a matrix is the 2-norm of the vector of its singular values. If the matrix is symmetric, the singular values are the absolute values of the eigenvalues. We thus have the following corollary for the particular situation of the Kirchhoff index.

\begin{corollary} Let $L$ be the Laplacian of a connected graph $G$, and let $0 =\lambda_1 < \lambda_2 \leq \cdots \leq \lambda_n$ be its eigenvalues. Let the components of $x$ be i.i.d.\ uniformly in $\{-1,1\}$. Then
\[
\V[x^TL^\dagger x] = 2 \left(  \sum_{i=2}^n \frac{1}{\lambda_i^2} - \sum_{i=1}^n (L^\dagger)_{ii}^2  \right).  
\]
\end{corollary}
\begin{proof} Since $L^\dagger$ is symmetric, Theorem~\ref{Hutch_standard:thm} gives $\V(x^TL^\dagger x) = 2 \| \offdiag(L^\dagger)\|_F^2$ which in turn is equal to $  2 \big( \| L^\dagger\|_F^2- \sum_{i=1}^n (L^\dagger)_{ii}^2\big)$. The corollary now follows observing that the non-zero eigenvalues of $L^\dagger$ are the inverses of those of $L$. 
\end{proof}

The \textit{Hutchinson estimator} draws $N$ independent samples of Rademacher vectors $x^{(i)}, i=1,\ldots,N$, and approximates
\begin{equation} \label{plain_Hutchinson:eq}
\widehat \tr^{\hutch}_N(B) = \frac{1}{N} \sum_{i=1}^N (x^{(i)})^T B x^{(i)} \approx \tr(B).
\end{equation}

From Theorem~\ref{Hutch_standard:thm} we know that $\hat \tr^{\hutch}_N$ is an unbiased estimator, $\E[\hat \tr^{\hutch}_N(B)] = \tr(B)$, and that its variance is given by $\frac{1}{2N} \| \offdiag(B+B^T)\|_F^2$. With a variance proportional to $\frac{1}{N}$, the size of a confidence interval for Hutchinson's estimator decreases only as $\frac{1}{\sqrt{N}}$, an inevitable drawback of any Monte Carlo method. 
\revision{
A probabilistic error bound from \cite{AvronToledo2011} is given in Theorem~\ref{error_bound_hutch:thm}.

\begin{theorem} \label{error_bound_hutch:thm}
    Let $B$ be a symmetric positive semi-definite matrix and let the relative accuracy $\varepsilon_\text{rel} > 0$ and the probability $\delta \in (0,1)$ be fixed.
    Then the Hutchinson estimate $\widehat \tr_N^{hutch}(B)$ with $N \geq 6 \, \varepsilon_\text{rel}^{-2} \log(\frac{2 \operatorname{rank}(B)}{\delta})$ satisfies
    $$ |\widehat \tr^{hutch}(B) - \tr(B)| \leq \varepsilon_\text{rel} \, \tr(B)$$
    with probability at least $1 - \delta$.  
\end{theorem}
}

To improve the efficiency of Hutchinson's method one thus seeks modifications where the variances of the stochastic variables involved and/or the cost of their evaluation are decreased. 
\revision{One way to reduce the variance is through randomized low-rank approximation, as done in the Hutch++ method which we brief\/ly review in Section~\ref{Hutch++:sec}.
In Section~\ref{MLMC_Kirchhoff:sec} we then suggest two other modifications based on the \textit{multilevel Monte Carlo} principle which turn out to be more efficient than Hutch++ when estimating the Kirchhoff index.}

\revision{
\subsection{Hutch++}
\label{Hutch++:sec}
A recent variant of the Hutchinson method is the Hutch++ estimator introduced in \cite{Hutch++} and further developed in \cite{PerssonCortinovisKressner21}. The idea underlying Hutch++ is to use $k$ random vectors $v_1,\ldots, v_k$, usually independent Rademacher or standard Gaussian vectors, to first approximate $s$ eigenvectors belonging to the $s$ largest eigenvalues of $B$. These are obtained as orthonormal vectors $q_1,\ldots,q_s$ from the QR-decomposition of $A\cdot [v_1|\cdots|v_k]$. With $Q = [q_1|\cdots|q_s]$ and $\Pi = QQ^T$ the orthogonal projector on the column range of $Q$, one then uses the decomposition $B = (I-\Pi)B + \Pi B$ to obtain
\begin{equation*}\label{Hutch++:eq}
\tr(B) = \tr((I-\Pi)B) + \tr(\Pi B) = \tr((I-\Pi)B(I-\Pi)) + \tr(Q^TBQ).
\end{equation*}
Note that for the last equality we used the cyclic property of the trace, $\tr(AB) = \tr(BA)$, and the fact that $(I-\Pi) = (I-\Pi)^2$. The term $\tr(Q^TBQ)$ is the trace of an $s \times s$ matrix and can be obtained directly, i.e.\ non-stochastically, while the term $\tr((I-\Pi)B(I-\Pi))$ can be estimated using Hutchinson's method. The variance is reduced, since $I-\Pi$ approximately deflates the large eigenvectors in $B$. A qualitative result from \cite{Hutch++} is given in the next Theorem.
\begin{theorem}
    Let the relative accuracy $\varepsilon_\text{rel} > 0$ and the probability $\delta \in (0,1)$ be fixed.
    Assume that the  Hutch++ estimator is implemented with 
    \[
    m \approx \mathcal{O} (\varepsilon_\text{rel}^{-1} \sqrt{\log(1/\delta)} + \log(1/\delta) )
    \]
    matrix-vector multiplications. Then for any positive semi-definite matrix $A$ the estimate $\widehat\tr^{\hutch++}(A)$ satisfies the inequality
    $$ |\widehat \tr^{\hutch++}(A) - \tr(A)| \leq \varepsilon_\text{rel} \, \tr(A)$$
    with probability at least $1 - \delta$.
\end{theorem}

For Hutch++ the number of matrix-vector products $m$ has to be fixed a priori.
An adaptive variant of Hutch++ is presented in \cite{PerssonCortinovisKressner21}. It determines a near-optimal $m$ for a given error tolerance and failure probability.
This is done by iteratively increasing the rank $s$, where in each step the number of samples needed for the Hutchinson estimator for $\tr((I-\Pi)B(I-\Pi))$ is estimated, until $m(s)$ is minimized.
This practical implementation allows for a fair comparison with other trace estimation methods, as these are usually also  implemented for a fixed error tolerance.
}

\subsection{Multilevel Monte Carlo}
Multilevel Monte Carlo, cf.\ \cite{GilesMLMC}, starts with the decomposition of a random variable $f$ into a sum of stochastically independent variables $f_k$ (considered to be associated with a ``level'' $k$),
\begin{equation} \label{multilevel_dec:eq}
f = \sum_{k=1}^K f_k.
\end{equation}

We then have $\E[f] = \sum_{k=1}^K \E[f_k]$, and we can estimate each $\E[f_k]$ as the mean of $N_k$ samples $f_k^{(i)}$ of $f_k$.
The variance for the resulting estimator
\begin{equation} \label{multilevel_estimator:eq}
\sum_{k=1}^{K} \frac{1}{N_k} \sum_{i=1}^{N_k} f_k^{(i)}
\end{equation}
is then 
\[
\V\left[\sum_{k=1}^{K} \frac{1}{N_k} \sum_{i=1}^{N_k} f_k^{(i)}\right] = 
\sum_{k=1}^{K} \frac{1}{N_k} \V\left[f_k\right].
\]

If for each $f_k$ we know its variance $V_k$ and the cost $C_k$ for the evaluation of one sample, we can (approximately) minimize the total cost for a given target variance $\varepsilon^2$ for the estimator \eqref{multilevel_estimator:eq} by solving the constrained minimization problem
\begin{equation} \label{constrained_min:eq}
\text{find } N_1,\ldots, N_K \text{ which minimize } C:= \sum_{k=1}^K N_kC_k \text{\ s.t.\ } \sum_{k=1}^K\frac{V_k}{N_k} = \varepsilon^2.
\end{equation}

Its non-integer solution can be found via Lagrange multipliers; see, e.g., 
\cite{GilesMLMC}. We formulate the result as Proposition~\ref{sol_constrained_min:prop}.

\begin{proposition} \label{sol_constrained_min:prop} Let $C_k$ be the cost of one sample for $f_k$ and let $V_k$ be the variance of $f_k$. 
Then the solution $(N_1,\ldots,N_K)$ of the constrained minimization problem \eqref{constrained_min:eq} is 
\[
N_k = \frac{1}{\varepsilon^2} \sqrt{\frac{V_k}{C_k}} \cdot \sum_{j=1}^K \sqrt{C_jV_j}, \enspace k=1,\ldots,K,
\]
and the corresponding value for the minimal total cost $C$ is  $\displaystyle C = \frac{1}{\varepsilon^2} \cdot \Big( \sum_{j=1}^K \sqrt{C_j V_j}\Big)^2$.  
\end{proposition}

In practice we use upward rounding to obtain close to optimal integer values for the sample sizes $N_k$.

\subsection{Multilevel Monte Carlo for the Kirchhoff Index}\label{MLMC_Kirchhoff:sec}

To derive specific multilevel Monte Carlo methods for the stochastic estimation of the Kirchhoff index, we start with a general framework based on an additive decomposition 
\[
L^\dagger = \sum_{k=1}^K G_k, \enspace G_k \in \mathR^{n \times n} \text{ for } k=1,\ldots, K.
\]
Then we have
\[
\tr(L^\dagger) = \sum_{k=1}^K \tr(G_k).
\]
The traces $\tr(G_k)$ are the expected values of random variables $g_k = x^TG_kx$ with a Rademacher vector $x$. We use Hutchinson's method for each trace as an unbiased estimator.  
\revision{
$$\widehat \tr^{MLMC}(L^\dagger) =  \sum_{k=1}^K \widehat \tr^{hutch}_{N_k}(G_k)$$

Using the error bound stated in Theorem~\ref{error_bound_hutch:thm} for the individual Hutchinson estimates, one immediately obtains an upper bound
for the difference between the multilevel Monte Carlo estimate of the trace and its exact value as we formulate in the following proposition.

\begin{proposition} \label{error_bound:prop}
    Let the relative accuracy $\varepsilon_\text{rel} > 0$ and the probability $\delta \in (0,1)$ be fixed.
    Given a multilevel Monte Carlo estimator $\tr^{MLMC}(L^\dagger)$ of the trace with the number of samples $N_k \geq 6 \, \varepsilon_\text{rel}^{-2}\log(\frac{2 \operatorname{rank}(G_k)}{\delta_k})$ such that $\sum_{k=1}^K \delta_k = \delta$.
    Then the inequality
    $$ |\widehat \tr^{MLMC}(L^\dagger) - \tr(L^\dagger)| \leq \varepsilon_\text{rel} \, \tr(L^\dagger)$$
    holds with probability at least $1 - \delta$.
\end{proposition}

}

\revision{
In this paper we consider matrices $G_k$ that arise as differences within a telescopic sum, i.e.,\ we have
\begin{equation}
    \label{telescopic_dec:eq}
L^\dagger = \sum_{k=1}^{K-1} \left( F_k-F_{k+1} \right) + F_K,\enspace \text{ where } F_1 = L^\dagger.
\end{equation}
Of course, a good choice for the matrices $F_k$ should be such that the variances of the Hutchinson estimator for $\tr(F_k-F_{k+1})$ is small when the cost for a sample is high. We will consider two such choices which both exploit the efficiency of the LAMG method with its multigrid hierarchy; see Sections~\ref{MLMC-MG:sec} and \ref{MLMC-TS:sec}.
}

Algorithm~\ref{Multilevel_Trace_Estimator:alg}, together with Algorithms~\ref{MLE_Sample:alg} and \ref{MLE_updateN:alg}, gives the details on how to implement the multilevel Monte Carlo estimator for the Kirchhoff index with 
\revision{any decomposition}
of the form \eqref{telescopic_dec:eq}. The algorithm performs an outer loop over the number of samples and an inner loop over the number of active levels. A level becomes inactive if the number of samples has reached its optimal value $N_k$ according to Proposition~\ref{sol_constrained_min:prop}, 
wherein---the exact variances being unknown---we use empirical variances. The empirical variances $V_k$ are updated after each pass through the loop over the samples using the numerically stable update from \cite{RecursiveVarWelford}, and the optimal numbers of samples $N_k$ for the remaining active levels are then 
determined taking into account that some levels may (and eventually will) have become inactive. The process of determining optimal numbers of samples $N_k$ 
is started only after a fixed number $N_{\min}$ of samples has been computed on all levels. This provides us with first empirical variances approximating the exact variances.  


    \begin{algorithm}
		\caption{Multilevel Trace Estimator}
		\label{Multilevel_Trace_Estimator:alg}
		\begin{algorithmic}[1]
			\Require Multilevel decomposition \eqref{telescopic_dec:eq}, minimal number of samples $N_\text{min}$, costs $\mathbf{C} = (C_1, \dots, C_K)$ per sample  at levels $k=1,\ldots,K$, target relative accuracy $\varepsilon_\text{rel}$
			\Ensure stochastic estimate $H^\text{ML}$ for $\tr(L^\dagger)$, empirical variance $V^\text{ML}$, total cost $C^\text{ML}$
			\State $\mathbf{H} = (H_1, \dots, H_K) \gets \mathbf{0}$ \Comment{initialization}
			\State $\mathbf{V} = (V_1, \dots, V_K) \gets \mathbf{0}$
			\State $\mathbf{N} = (N_\text{min}, \ldots,N_\text{min})$ \Comment{same minimal number of samples for all levels} 	
			\For{$i =1,\ldots, N_\text{min}$} \Comment{Initial sampling phase}
				\State $\mathbf{H}, \mathbf{V} \gets$ \Call{addSample}{$i, \mathbf{N}, \mathbf{H}, \mathbf{V}$}
                \Comment{see Algorithm~\ref{MLE_Sample:alg}}
			\EndFor 
			
			\State $H^\text{ML} \gets \sum_{k=1}^{K} H_k$ 
			\State $\varepsilon_\text{abs} \gets \max \{H^\text{ML} \,\varepsilon_\text{rel}  ,  \sqrt{n} \, \varepsilon_\text{solver}\}$
			\State $\mathbf{N} \gets $ \Call{updateN}{$i, \mathbf{N}, \mathbf{V},\mathbf{C}, \varepsilon_\text{abs}$}
            \Comment{see Algorithm~\ref{MLE_updateN:alg}}
			\While{$i < \max(\mathbf{N})$}  \Comment{Adaptive sampling phase}
				\State $i \gets i+1$
				\State $\mathbf{H}, \mathbf{V} \gets$ \Call{addSample}{$i, \mathbf{N}, \mathbf{H}, \mathbf{V}$}
					\State $\mathbf{N} \gets $ \Call{updateN}{$i, \mathbf{N}, \mathbf{V},\mathbf{C}, \varepsilon_\text{abs} $}
			\EndWhile	
			\State $H^\text{ML} \gets \sum_{k=1}^{K} H_k$
			\State $V^\text{ML} \gets \sum_{k=1}^{K} \frac{1}{N_k} V_k$
			\State $C^\text{ML} \gets \sum_{k=1}^{K} N_k C_k$
		\end{algorithmic}
	\end{algorithm}

    \begin{algorithm}
		\caption{Adding a Sample to the Multilevel Trace Estimator}
		\label{MLE_Sample:alg}
		\begin{algorithmic}[1]
			\Function{addSample}{$i, \mathbf{N},\mathbf{H}, \mathbf{V}$}
			\For{$k = 1,\dots,K$ with $i \leq N_k$} \Comment{compute $i$th sample on level $k$}
			\State generate Rademacher vector $\mathbf{x}$ 
			\State $f_k \gets \mathbf{x}^\ast F_k \mathbf{x}$
			\If{$k = K$}
			\State $g_k \gets f_k$
			\Else
			\State $f_{k+1} \gets \mathbf{x}^\ast F_{k+1} \mathbf{x}$
			\State $g_k \gets f_k - f_{k+1}$
			\EndIf 
			\State $H_k^\text{old} \gets H_k$
			\State $H_k \gets H_k + (g_k - H_k)/i$ \Comment{Update estimate}
			\State $V_k \gets V_k + (g_k - H_k^\text{old})(g_k - H_k)$ \Comment{Update empirical variance}
			\EndFor
			\State \Return $\mathbf{H}, \mathbf{V}$
			\EndFunction
		\end{algorithmic}
	\end{algorithm}

    \begin{algorithm}
		\caption[Update of N based on Prop.~\ref{sol_constrained_min:prop}]{Update of $\mathbf{N}$ based on Prop.~\ref{sol_constrained_min:prop}}
		\label{MLE_updateN:alg}
		\begin{algorithmic}[1]
			\Function{updateN}{$i, \mathbf{N}, \mathbf{V},\mathbf{C}, \varepsilon_\text{abs}$}
			\State $\hat\varepsilon_\text{abs}^2 \gets \varepsilon_\text{abs}^2 - \sum_{k=1,i > N_k}^{K} \frac{1}{N_k} V_k$ 
            \Comment{level $k$ is inactive if $i > N_k$, $\hat\varepsilon_\text{abs}^2$ is target variance on remaining active levels}
			\State $\mu = \left(\frac{1}{\hat\varepsilon_\text{abs}^2} \sum_{k=1, i \leq N_k}^{K} \sqrt{C_k V_k}  \right)^2$
			\For{$k = 1,\dots,K$ with $i \leq N_k$}
			\State $N_k = \max \left\{ i, \sqrt{\mu \frac{V_k}{C_k}} \right\}$
			\EndFor
			\State \Return $\mathbf{N} =(N_1,\ldots,N_K)$
			\EndFunction
		\end{algorithmic}
	\end{algorithm}

We continue formulating and discussing two
\revision{specific variants of the multilevel Monte Carlo schemes for the Kirchhoff index}, both based on LAMG.

\subsubsection{Multigrid Multilevel Monte Carlo}
\label{MLMC-MG:sec}

\begin{definition}\label{multigrid_multilevel:def}\cite{MultilevelTraceEstimation,HallmanTroester2022} 
Let $L \in \mathR^{n \times n}$ be a graph Laplacian. Moreover, let $L_k \in \mathR^{n_k \times n_k}$ and $P_k: \mathR^{n_{k+1}} \to \mathR^{n_k}$, $k=1,\ldots,K$ be the graph Laplacians and prolongation operators, respectively, constructed during the LAMG setup phase; see Section~\ref{LAMG:subsec}. Finally, let the accumulated prolongation operators $\accP_k$ be given as
\[
\accP_k: \mathR^{n_k} \to \mathR^{n_1}, \enspace \accP_k = P_1 \cdots P_{k-1},  
\]
which prolongate from level $k$ all the way up to the finest level 1.
The \textit{multigrid multilevel Monte Carlo method} is defined by choosing $F_k = \accP_k L_k^\dagger \accP_k^T$ in decomposition \eqref{telescopic_dec:eq}.     
\end{definition}

The rationale behind multigrid multilevel Monte Carlo is as follows: The operator hierarchy constructed in LAMG is such that at each level $k$ the eigenvectors belonging to small non-zero eigenvalues of $L_k$ (and thus to the large eigenvalues of $L_k^\dagger$) are well approximated by the prolongated eigenvectors belonging to the large eigenvalues of $L_{k+1}^\dagger$. 

This provides a heuristic argument that the Frobenius norm of  $F_{k+1}-F_{k}$ is small, particularly for smaller values of $k$, where we do not have many factors in the accumulated prolongation operators. And since the Frobenius norm is related to the variance of the Hutchinson estimator according to Theorem~\ref{Hutch_standard:thm}, we can expect a relatively small variance in these cases. At the same time, the cost of evaluating $x^TF_kx$ for some Rademacher vector $x$ is essentially given by the cost for obtaining $z = \accP^Tx$ plus the cost of computing $L_k^\dagger z$. The latter can be done by using LAMG and the constructed operator hierarchy starting from level $k$. This implies that the cost for one stochastic estimate decreases as $k$ increases.

\subsubsection{Truncated Solver Multilevel Monte Carlo}
\label{MLMC-TS:sec}

To describe the second multilevel Monte Carlo scheme, we look at the iterates $ y^{(m)}$ of the LAMG method for computing $L^\dagger x$ for a given vector $x$ with starting vector $y^{(0)} = 0$. Here, $m$ is the iteration index, with one iteration corresponding to one multigrid cycle of LAMG. 
For a given number $m$ of iterations we now define the matrix $F^{(m)}$ by its action on a vector $x$ as
\begin{equation} \label{truncated_iteration:eq}
F^{(m)} x = y^{(m)}.
\end{equation}
We thus obtain $F^{(m)} x$ by performing $m$ cycles of LAMG. It is crucial to note that $F^{(m)}$ does not depend on $x$, because LAMG is a \textit{stationary} iterative method.

\begin{definition} \label{truncated_multilevel:def}
\cite{TruncatedSolverBali}
Let $L \in \mathR^{n \times n}$ be a graph Laplacian and assume that an LAMG method has been set up for $L^\dagger$. Let $m_1,\ldots,m_K$ be a strictly decreasing sequence of iteration numbers for LAMG and define $F_k = F^{(m_k)}$ with $F^{(m_k)}$ from \eqref{truncated_iteration:eq}. 
The \textit{truncated solver multilevel Monte Carlo method} is the method with this choice for $F_k$ in \eqref{telescopic_dec:eq}. 
\end{definition}


Computationally, we obtain $F_{k-1}x - F_{k}x$  as $y^{(m_{k-1})}- y^{(m_k)}$, i.e.,\ we perform $m_{k-1}$ cycles of LAMG, store the intermediate iterate $y^{(m_k)}$ (note that $m_k < m_{k-1}$) and then take the difference with iterate $y^{(m_{k-1})}$.

The rationale behind the truncated solver approach is as follows: The work required to compute a sample decreases as $k$ increases, since we perform fewer and fewer iterations of LAMG. At the same time, being a stationary method, LAMG has the property that there exists a constant $q \in (0,1)$ and a norm $\|\cdot \|$ on $\mathR^n$ such that 
\[
\|y^{(m+1)} - L^\dagger x \| \leq q \|y^{(m)} - L^\dagger x \|,
\]
which implies
\[
\|y^{(m_{k-1})} - L^\dagger x \| \leq q^{m_{k-1}-m_{k}} \cdot \|y^{(m_k)} - L^\dagger x \|,
\]
which gives $\|F_{k-1}-F_{k}\| \leq q^{m_{k-1}-m_{k}}$ for the corresponding operator norm. This heuristically argues that the variance of the Frobenius norm of these differences, which is related to the variance of Hutchinson's estimator by Theorem~\ref{Hutch_standard:thm}, is smaller for larger  $m_{k-1}-m_{k}$. In the  light of these heuristics and since we aim at having small work for levels with high variance and vice versa, the recommendation is to choose a reverse geometric progression for the iteration numbers $m_k$, i.e.,\ $m_{k} \approx C b^{K-k}$ with $b > 1$.
To obtain an unbiased estimator the largest iteration index would have to be set to $m_1 = \infty$. However, in practice the constants $C$ and $b$ are chosen such that the iterate $y^{(m_1)}$ reaches a (relative) target accuracy on a set of random test vectors during the setup phase.

\section{Numerical Results}\label{experiments:sec}

All numerical experiments were performed using MATLAB\textsuperscript{TM} \revision{R2025b} on a \revision{desktop computer} with an \revision{Intel Core Ultra 7 262 processor} and \revision{64 GB RAM}.
\revision{
Our implementation of the estimators and the code to reproduce all figures in this paper is available at \href{https://git.uni-wuppertal.de/meissner/mlmc4trace}{https://git.uni-wuppertal.de/meissner/mlmc4trace}.
It uses version 2.2.1 of the LAMG MATLAB software; cf.~ \cite{lamg_code}.
For the comparison with Hutch++, we took version v1.0.0 of the adaptive variant of Hutch++; cf.~\cite{PerssonCodeHutch++}.
}

We evaluate the considered trace estimators on a diverse set of graphs with different structures and sizes, including instances with up to one million nodes. 
Delaunay triangulations are used as a synthetic example class that allows for scaling studies. 
In addition, we consider two classes of real-world networks from different applications.
One class consists of scale-free networks, i.e., networks whose degree distribution follows a power law. The other class contains real-world applications with varying degree distributions, none of which follow a power law.

\revision{
In all numerical experiments, the trace estimators are compared with respect to their computational cost using two different cost measures.
On the one hand, we report the number of arithmetic operations---a cost measure which is independent of hardware and implementation details.
On the other hand, we also report the wall-clock time---a measure of the practically observed performance on our computer with our implementation. This cost measure takes effects such as memory traffic, cache behavior, and vectorization into account.
In contrast to the operation count, the wall-clock time depends on the hardware, and also on the programming language and the amount of optimization invested in the implementation. In our Matlab experiments, the LAMG implementation relies a good deal on interpreted code, including many loops, which are traditionally slow for interpreted languages. On the other hand, the Matlab built-in functions for sparse matrix factorizations such as those forming the core of Hutchinson with direct factorization, call optimized pre-compiled code. Moreover, runtimes of the multilevel Monte Carlo method are additionally penalized by the fact that these tests require direct access to the coarser level solves within LAMG which would have been too laborious to optimize.  
}

\subsection{Delaunay Triangulations}
\label{Delaunay:sec}

Our first example class consists of graphs obtained from three-dimensional Delaunay triangulations. 
We consider $n$ randomly and uniformly distributed points $P = \{p_1, \dots, p_n \}$ in the unit cube $[0,1]^3$. A \textit{triangulation} subdivides the convex hull of $P$ into tetrahedra whose vertices belong to $P$. The Delaunay triangulation additionally requires that the circumsphere of each tetrahedron contains no points of $P$ in its interior \cite{Delaunay3D}.

\begin{figure}
\mbox{} \hfill
\raisebox{2.5cm}{
\begin{small}
\revision{
    \begin{tabular}{|c|c|}
        \hline
        $n$ &  $\operatorname{nnz}(L)$ \\ \hline
        $10^2$ & 1\,414 \\
        $10^3$ & 15\,822 \\
        $10^4$ & 162\,936 \\
        $10^5$ & 1\,645\,344 \\
        $10^6$ & 16\,498\,980 \\ 
        $10^7$ & 165\,175\,608  \\ 
        \hline	
    \end{tabular}
    }
\end{small}
}
\hfill
\includegraphics[width=0.5\linewidth,trim={2cm 1cm 2cm 1.5cm},clip]{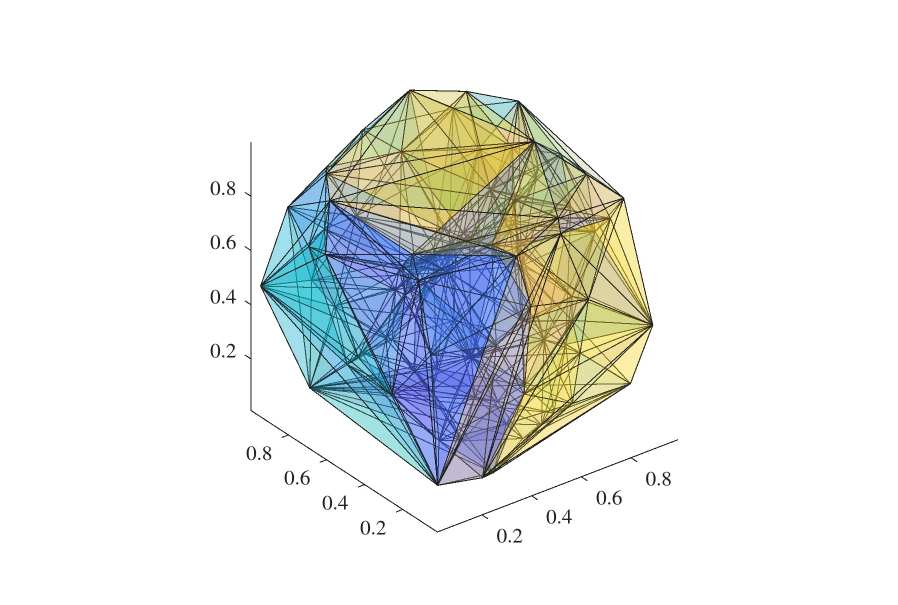}
\hfill\mbox{}
\caption{Three-dimensional Delaunay triangulations. 
Left: Matrix size $n$ and number of nonzeros $\operatorname{nnz}(L)$ for the graph Laplacian. 
Right: Triangulation with 100 points in the unit cube.}
\label{fig: Delaunay data}
\end{figure}

The triangulation defines a graph $G = (\mathcal{V},\mathcal{E})$ with nodes $\mathcal{V} = \{1,\dots,n\}$ and edges corresponding to the tetrahedral edges. 
We consider point sets with 
\revision{$n \in \{10^2,10^3,10^4,10^5,10^6,10^7\}$.}
The triangulation for each set $P$ is generated in MATLAB using \texttt{delaunayTriangulation}.
The dimension $n$ and number of nonzeros $\operatorname{nnz}(L)$ of the corresponding graph Laplacian are reported in Figure~\ref{fig: Delaunay data}.
The figure also visualizes a triangulation with $n = 100$ points.

\begin{figure}
\centerline{
\includegraphics[width=0.5\textwidth]{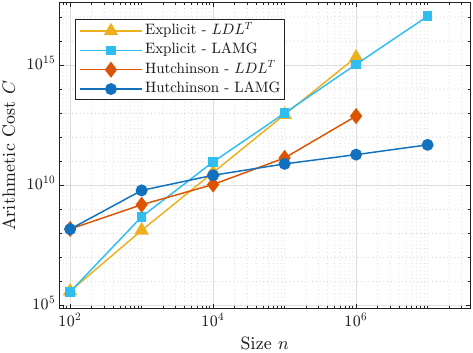}
\includegraphics[width=0.5\textwidth]{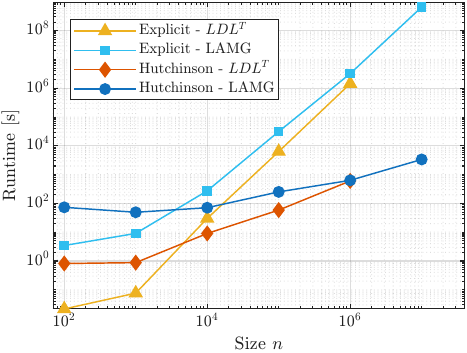}}
\caption{
\revision{
The plain Hutchinson methods compared to explicit computation of the trace of $L^\dagger$ for the Delaunay triangulations.
Left: Arithmetic cost (operation count).
Right: Runtime.
}
}
\label{cost_delauny:fig}
\end{figure}

In a first numerical experiment, we compare the cost of two variants of the plain Hutchinson estimator \eqref{plain_Hutchinson:eq}, one using LAMG and one using MATLAB's sparse $LDL^T$ factorization \texttt{ldl.m} on \eqref{augmented_Laplace:eq} to evaluate $L^\dagger x$ for each sample vector $x$. Since in applications the Kirchhoff index typically does not require high precision, we target a relative accuracy of $\varepsilon_{\text{rel}}=10^{-3}$ for the Kirchhoff index. 
For reference, we also report the cost of explicit trace computation which computes $e_i^TL^\dagger e_i$ for all $n$ unit vectors $e_i$. We again have two variants, one using LAMG as a solver, the other one using $LDL^T$-factorization.

Figure~\ref{cost_delauny:fig}
\revision{shows the computational cost (left plot), measured in arithmetic operations using  \eqref{eq:costLAMG}, and the runtime (right plot) 
as functions of the number of nodes $n$.}
Note that both axes use a logarithmic scale, which allows to easily distinguish the asymptotic scaling of the different approaches.
We see that for increasing $n$, explicit trace computation using $LDL^T$ factorization features an observed complexity of 
$\mathcal{O}(n^{2.4})$, while the version using LAMG shows a \revision{lower} complexity of roughly $\mathcal{O}(n^{2.1})$.
Since the graph Laplacians of the Delaunay triangulations are sparse with $\operatorname{nnz}(L) \sim \mathcal{O}(n)$, this results in an empirical cost of
$\mathcal{O}(n^{1.4})$
and 
$\mathcal{O}(n^{1.1})$, respectively, per sample. 
These complexities reflect that the setup cost for the $LDL^T$ variant scales much worse than that of the variant using LAMG, and that each LAMG solve scales almost optimally with cost close to $\mathcal{O}(n)$. 
\revision{We observe the same scaling behavior also for the run time, where for small $n$, though, the runtime for the LAMG variant is substantially higher than for the $LDL^T$ variant. The LAMG variant catches up for $n=10^6$, and for
$n=10^7$ the sparse $LDL^T$-factorization fails because it runs out of memory.} 

\begin{figure}
\centerline{
\includegraphics[width=0.475\textwidth]{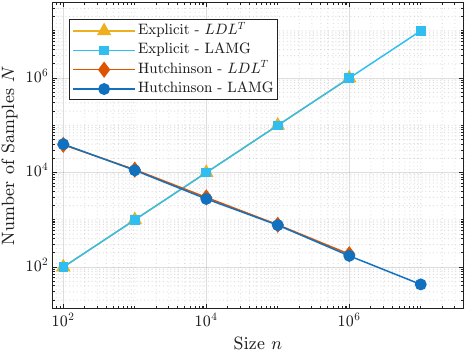}
\includegraphics[width=0.5\textwidth]{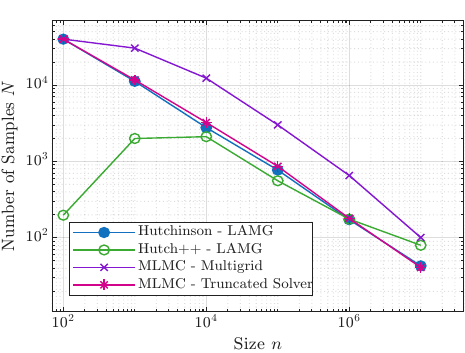}}
\caption{
\revision{
Number of samples (summed over all levels) for computing the trace of $L^\dagger$ for the Delaunay triangulations.
Left: Plain Hutchinson methods compared to explicit computation.
Right: Multilevel Monte Carlo methods compared to plain Hutchinson and Hutch++ with LAMG.
}
}
\label{N_delauny:fig}
\end{figure}

The Hutchinson estimator with its decreased accuracy exhibits significantly better scaling. Combined with the $LDL^T$ factorization, the overall cost \revision{and runtime grow} approximately as $\mathcal{O}(n^{1.1})$. Using LAMG as a solver instead leads to sublinear growth with empirical cost $\mathcal{O}(n^{0.6})$. 
This behavior is explained by the number $N$ of samples required to reach the desired relative accuracy $\varepsilon_\text{rel} = 10^{-3}$, as shown in the left plot of Figure~\ref{N_delauny:fig}. 
While explicit trace computation requires $n$ solves, the number of Hutchinson samples decreases with increasing $n$. For the Delaunay graphs, we observe approximately $N \sim \mathcal{O}(n^{-0.5})$.

For 
\revision{$n=10^7$}, the cost reduction of plain Hutchinson compared with explicit trace computation exceeds \revision{five} orders of magnitude when using LAMG.
These results demonstrate that for large-scale graphs we have to rely on both stochastic estimation and iterative instead of direct solves for each sample. 
In all subsequent experiments we therefore focus on LAMG as a solver and on the variance reduction techniques introduced in Section~\ref{stochastic_estimation:sec} for the Hutchinson estimator. 

\begin{figure}

\centerline{
\includegraphics[width=0.5\textwidth]{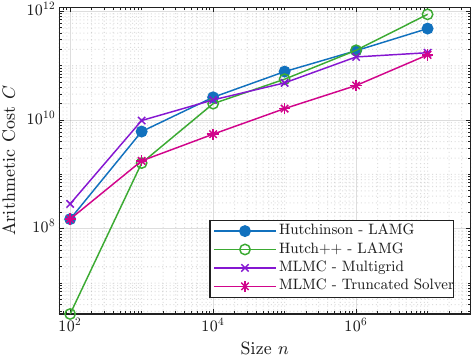}
\includegraphics[width=0.5\textwidth]{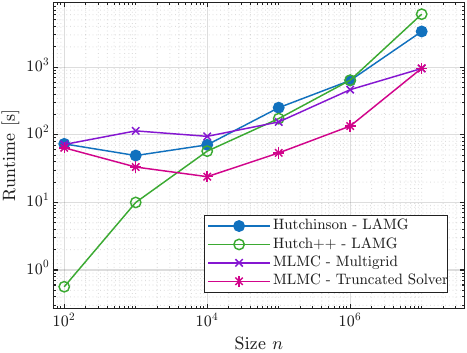}}
\caption{
\revision{The multilevel Monte Carlo methods compared to plain Hutchinson and Hutch++ with LAMG for computing the trace of $L^\dagger$ for the Delaunay triangulations.
Left: Arithmetic cost (operation count).
Right: Runtime.
Hutchinson-LAMG data points are repeated from Figure~\ref{cost_delauny:fig}.
}
}
\label{cost_MLMC_delauny:fig}
\end{figure}

In our next experiment for Delaunay triangulations we compare the two multilevel Monte Carlo approaches of Section~\ref{stochastic_estimation:sec} with the plain Hutchinson estimator \revision{and Hutch++}. Figure~\ref{cost_MLMC_delauny:fig} reports the 
\revision{arithmetic cost and runtime}
required to reach $\varepsilon_{\text{rel}}=10^{-3}$. 
For the smallest instance $n=10^2$, 
\revision{the multilevel Monte Carlo approaches and the plain Hutchinson estimator}
perform similarly because the LAMG hierarchy consists of only a single level and the solver converges in one multigrid cycle. As a result, the two multilevel methods coincide with plain Hutchinson.
\revision{For this instance the low-rank approximation in Hutch++ is very efficient, yielding the smallest cost and runtime.}
For the larger graphs, the multilevel methods have a lower total cost \revision{than plain Hutchinson and Hutch++, and this with respect to both cost measures, arithmetic work and time.} 
In both multilevel methods we used the optimal sample distribution over the hierarchy according to Proposition~\ref{sol_constrained_min:prop}. 

\begin{figure}
\centerline{
\includegraphics[width=0.5\textwidth]{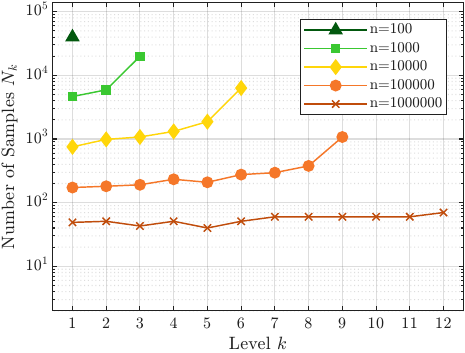}
\includegraphics[width=0.5\textwidth]{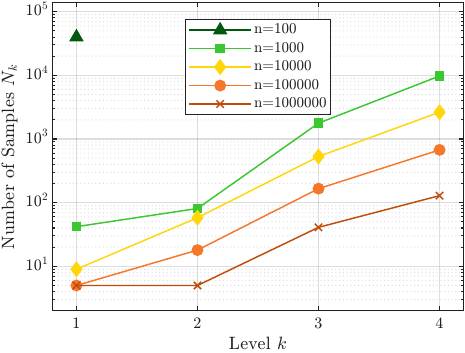}}
\caption{
\revision{
Number of samples per level used in the two multilevel Monte Carlo methods for computing the trace of $L^\dagger$ for the Delaunay triangulations.
Left: Multigrid multilevel Monte Carlo.
Right: Truncated solver multilevel Monte Carlo.
}
}
\label{N_MLMC_delauny:fig}
\end{figure}

The truncated solver approach achieves 
\revision{the lowest cost and runtime for the tested instances from $n=10^4$ up to $n=10^7$}, reducing the cost by roughly a factor of \revision{seven} compared with plain Hutchinson. The asymptotic scaling of both methods is essentially identical.  
This can be explained by observing that the total number of samples across all levels is almost the same as for plain Hutchinson with LAMG, 
\revision{as visualized in right plot of Figure~\ref{N_delauny:fig}.}
From the right plot in Figure~\ref{N_MLMC_delauny:fig}, we additionally see that the optimal numbers of samples are distributed logarithmically over the four levels, with the largest number of samples used on the last level and typically only the minimal number of five samples is used on the first level. 
Since LAMG requires at most 20 iterations to converge, the costs of the truncated solves differ only by a relatively small factor across the four levels. Consequently, the overall scaling of the truncated solver method is again determined by the cost of a single LAMG cycle on the finest level, similarly to the plain Hutchinson estimator. We should mention, however, that  additional improvements of the truncated solver method versus plain Hutchinson arise when a higher accuracy is required.


Multigrid multilevel Monte Carlo distributes samples more evenly across the levels as can be seen in the left part of Figure~\ref{N_MLMC_delauny:fig}. 
Overall, it 
uses more samples than plain Hutchinson or the truncated solver approach. This still results in a smaller cost than for plain Hutchinson, since the cost per sample decreases strongly across the levels and increasingly more samples are evaluated on increasingly smaller coarse-level problems.

As we see in Figure~\ref{cost_MLMC_delauny:fig}, for graphs up to $n=10^3$, multigrid multilevel Monte Carlo does not yet provide an advantage in computational cost over plain Hutchinson. Once the hierarchy contains several levels, however, the multilevel structure begins to pay off 
Moreover, multigrid multilevel Monte Carlo exhibits a superior scaling behavior. 
For the largest tested instance \revision{$n=10^7$}, the computational cost \revision{(arithmetic and time)} has become comparable to that of the truncated solver multilevel Monte Carlo method. 
For even larger graphs, we expect the multigrid multilevel Monte Carlo estimator to eventually outperform the truncated solver approach.

\subsection{Scale-free networks}
The second example class consists of scale-free graphs representing real-world networks. Their common property is that the degree distribution of the nodes follows a power law asymptotically.

A common instance of scale-free graphs are social networks. We selected two matrices from the SNAP (Stanford Network Analysis Platform) network data set that describe social networks.
The first matrix \textit{email-Enron} represents the email communication network of the former US energy company Enron \cite{EmailEnron}. The original data describes a directed graph in which the nodes correspond to email addresses within the network. An edge exists from address $i$ to $j$ if address $i$ has sent at least one email to $j$.
Additionally, all communication with non-Enron email addresses is summarized by edges to sink and source nodes in the network.
A second matrix from the SNAP Network Dataset is \textit{sx-askubuntu} \cite{askubuntu}. This temporal network describes interactions on the Stack Exchange site ``Ask Ubuntu''. The edge weights of the directed graph are defined by the number of interactions between users over a period of more than 5 years. 

A related scale-free class of networks is similarity graphs. 
We chose the \textit{amazon-2008} network provided by the Laboratory for Web Algorithmics (LAW) at the Università degli Studi di Milano \cite{BoVWFI, BRSLLP}. The graph describes the similarity between books sold in the Amazon store.

The graph \textit{kmnist\_norm\_10NN} is related to data clustering, a common method in unsupervised machine learning \cite{kmnist}.
Its adjacency matrix is given by the Hadamard product of the similarity matrix of the $n$ data points and the connectivity matrix obtained by a $k$-nearest neighbors routine with $k=10$ classes. The graph \textit{kmnist\_norm\_10NN} is  undirected and (edge) weighted with $n=10\,000$ nodes and $166\,932$ edges.

The degree distributions of some technological infrastructure networks also follow a power law. 
We selected the matrix \textit{internet} from the Pajek data set \cite{internet}, representing a weighted directed graph which describes the connectivity of internet routers.

\begin{table}
    \centering
    \begin{tabular}{|l|r|r|}
			\hline
			Name & $n$ &  $\operatorname{nnz}(L)$ \\ \hline
            kmnist\_norm\_10NN  & 10\,000 & 166\,932 \\ 
            email-Enron         & 33\,696 & 395\,318 \\ 
            internet            & 124\,651 & 511\,891 \\ 
            sx-askubuntu        & 152\,599 & 1\,059\,041 \\ 
            amazon-2008         & 735\,323 & 7\,782\,267 \\ 
            \hline	
		\end{tabular}
    \caption{Matrix size $n$ and number of nonzeros $\operatorname{nnz}(L)$ for the Laplacians of the scale-free graphs.}
    \label{scale-free-graphs:tab}
\end{table}

We turned all directed graphs in this class into undirected graphs, keeping all edges. 
If the graph was not connected, we chose its largest connected component for our examples.
The size $n$ and number of non-zeros of the resulting graph Laplacians can be found in Table~\ref{scale-free-graphs:tab}.

\begin{figure}
\centerline{
\includegraphics[width=0.5\textwidth]{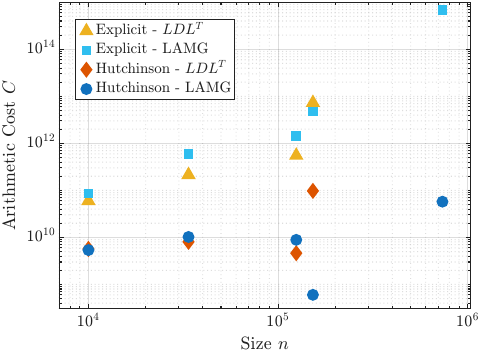}
\includegraphics[width=0.5\textwidth]{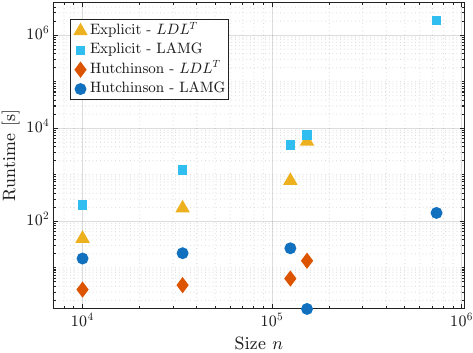}}
\caption{
\revision{
The plain Hutchinson methods compared to explicit computation of the trace of $L^\dagger$ for the scale-free graphs.
Left: Arithmetic cost (operation count).
Right: Runtime.
}
}
\label{cost_scale-free:fig}
\end{figure}

We now repeat the numerical experiments performed for the Delaunay triangulations: 
\revision{We first compare the explicit computation of the Kirchhoff index using plain Hutchinson with a  target relative accuracy of $\varepsilon_{\text{rel}}=10^{-3}$.
The respective costs in terms of arithmetic operations and runtime are visualized in Figure~\ref{cost_scale-free:fig}.
}

\revision{
For all matrices, plain Hutchinson is cheaper than explicit trace computation, in terms of both cost measures, independent of the chosen solver.
The larger the instances, the more significant the reduction of the cost by the stochastic approach.}
For \textit{kmnist\_norm\_10NN}, \textit{email-Enron}, and \textit{internet}, using MATLAB's sparse $LDL^T$ factorization still provides slightly better performance than LAMG. 
This is consistent with the observations for the Delaunay triangulations, where $LDL^T$ factorization remain competitive for small to moderately sized problems due to their lower setup overhead.
For larger graphs, this behavior changes. In the case of instance \textit{sx-askubuntu}, the Hutchinson estimator combined with LAMG already outperforms all other methods. 
For the largest instance, \textit{amazon-2008}, we run out of memory during the $LDL^T$ factorization, and the corresponding data points are therefore missing in the plot.
Overall, these results align with the observations for the Delaunay triangulations.
As the problem size increases, the explicit computation of the trace becomes increasingly expensive, and stochastic estimators provide substantial computational savings. 
At the same time, LAMG provides an efficient solver for large graphs.

\begin{figure}
\centerline{
\includegraphics[width=0.5\textwidth]{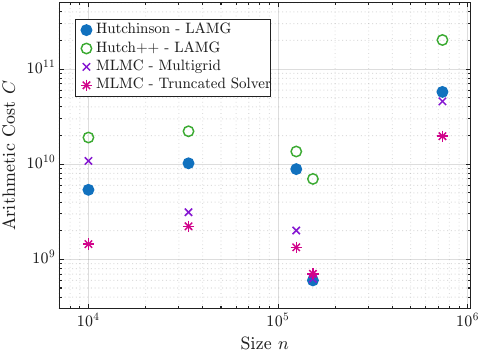}
\includegraphics[width=0.5\textwidth]{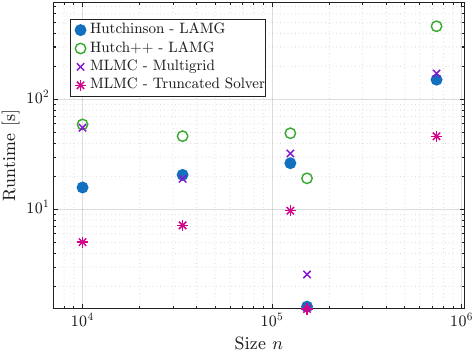}}
\caption{
\revision{
The multilevel Monte Carlo methods compared to plain Hutchinson and Hutch++ with LAMG for computing the trace of $L^\dagger$ for the scale-free graphs.
Left: Arithmetic cost (operation count).
Right: Runtime.
Hutchinson-LAMG data points are repeated from Figure~\ref{cost_scale-free:fig}.
}
}
\label{cost_MLMC_scale-free:fig}
\end{figure}


\begin{figure}
\centerline{
\includegraphics[width=0.5\textwidth]{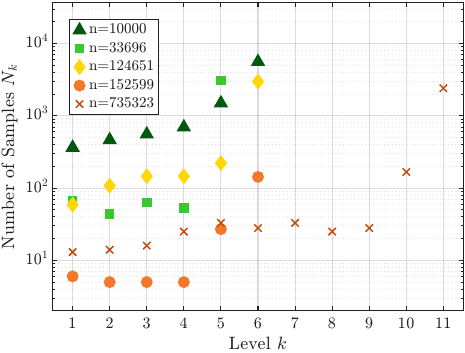}
\includegraphics[width=0.5\textwidth]{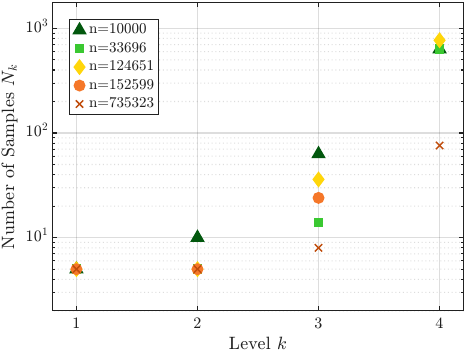}}
\caption{
\revision{
Number of samples per level used in the two multilevel Monte Carlo methods for computing the trace of $L^\dagger$  for the scale-free graphs.
Left: Multigrid multilevel Monte Carlo.
Right: Truncated solver multilevel Monte Carlo.
}
}
\label{N_MLMC_scale-free:fig}
\end{figure}

\revision{
Figure~\ref{cost_MLMC_scale-free:fig} now compares the arithmetic cost and runtime of the two multilevel Monte Carlo methods with plain Hutchinson and Hutch++.
For all instances the Hutch++ estimator shows the worst performance with respect to both cost measures. This aligns with the observations for the Delaunay triangulations. Generally speaking, Hutch++ is expected to perform less well than the multilevel Monte Carlo methods: It obtains a deflating subspace via randomized sampling, whereas in the multigrid multilevel Monte-Carlo approaches the deflating subspace is driven towards the largest eigenpairs much more efficiently through the use of coarse levels. And regarding plain Hutchinson, for our relatively low target accuracies the cost for the random sampling of the deflating subspace is not yet compensated for by a higher accuracy. 
}

We observe that the truncated solver approach achieves the lowest \revision{arithmetic cost and runtime} across all considered instances. This is due to how many samples were taken across levels as reported in the right plot in Figure~\ref{N_MLMC_scale-free:fig}.
The majority of samples are used on the cheaper levels, which correspond to performing only a few LAMG cycles.
As a result, the overall cost is reduced without significantly changing the total number of samples.

The multigrid multilevel Monte Carlo method yields a lower arithmetic cost than the plain Hutchinson estimator with LAMG for all but the smallest instance. 
For the second and third instances, \textit{email-Enron} and \textit{internet}, it already reaches an arithmetic cost close to that of the truncated solver approach. For the fourth instance, \textit{sx-askubuntu}, it even competes with the truncated solver method.
\revision{With respect to the runtime, the truncated solver method significantly outperforms all other methods on all problem instances, while multigrid multilevel Monte Carlo has runtimes similar to plain Hutchinson.}
The efficiency of  multigrid multilevel Monte Carlo depends strongly on the structure of the LAMG hierarchy, in particular on the number of levels and the rate at which the matrix size decreases across the hierarchy. The faster the number of nodes decreases from one level to the next, the more the cost per solve is reduced on the coarser levels.
This effect is reflected in the distribution of the number of samples shown in the left plot of Figure~\ref{N_MLMC_scale-free:fig}. For the largest instance, the number of nodes decreases relatively slowly across the levels, resulting in a more even distribution of the number of samples. In contrast, for \textit{sx-askubuntu}, the number of nodes decreases more rapidly, so that a larger fraction of samples is used on the lower-cost levels, making the multigrid multilevel Monte Carlo method particularly efficient for this instance.

\subsection{Other Real-World Graphs}

Table~\ref{other-graphs:tab} lists the non scale-free graphs that we consider as the third example class.
This is a quite diverse collection with no apparent common properties.

\begin{table}
    \centering
    \begin{tabular}{|c|l|r|r|}
			\hline
			instance & name                & $n$           &  $\operatorname{nnz}(L)$ \\ \hline
            1 &GaAsH6              & 61\,349       & 3\,381\,809 \\ 
            2 & usroads             & 126\,146      & 450\,046 \\ 
            3 & fe\_ocean           & 143\,437      & 962\,623 \\ 
            4 & Si87H76             & 240\,369      & 10\,661\,631 \\ 
            5 & Spielman\_k200      & 2\,686\,802   & 8\,100\,804 \\ 
            \hline	
		\end{tabular}
    \caption{Matrix size $n$ and number of nonzeros $\operatorname{nnz}(L)$ for the Laplacians of the non scale-free graphs.}
    \label{other-graphs:tab}
\end{table}

Transportation networks are typically not scale free; see \cite{Broido19}.
A representative example is the undirected graph \textit{usroads}, which models the US highway network in 2010 \cite{usroads}.
This graph is nearly planar. 
Another planar, not scale-free example is given by the finite-element matrix \textit{fe\_ocean} from Chris Walshaw's benchmarking sets for graph partitioning \cite{feocean}.

\begin{figure}
\centerline{
\includegraphics[width=0.5\textwidth]{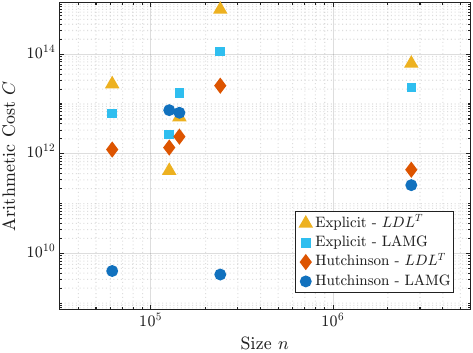}
\includegraphics[width=0.5\textwidth]{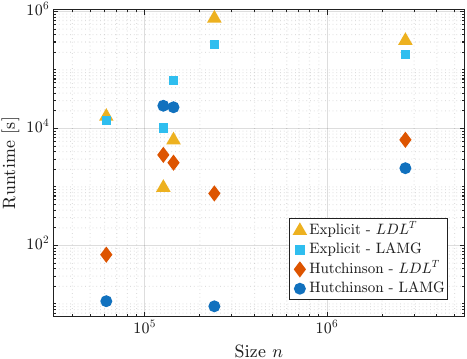}}
\caption{
\revision{
The plain Hutchinson methods compared to explicit computation of the trace of $L^\dagger$ for the non scale-free graphs.
Left: Arithmetic cost (operation count).
Right: Runtime.
}
}
\label{cost_non-scale-free:fig}
\end{figure}

\begin{figure}
\centerline{
\includegraphics[width=0.5\textwidth]{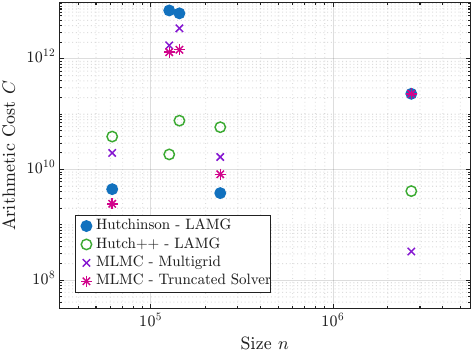}
\includegraphics[width=0.5\textwidth]{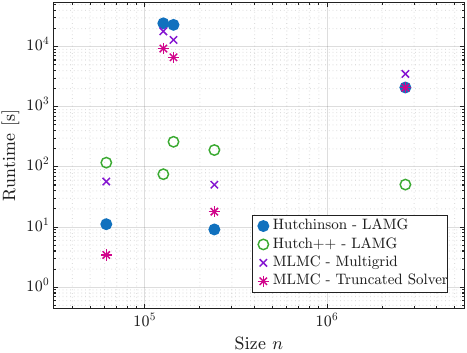}}
\caption{
\revision{
The multilevel Monte Carlo methods compared to plain Hutchinson and Hutch++ with LAMG for computing the trace of $L^\dagger$ for the non scale-free graphs.
Left: Arithmetic cost (operation count).
Right: Runtime.
Hutchinson-LAMG data points are repeated from Figure~\ref{cost_non-scale-free:fig}.
}
}
\label{cost_MLMC_non-scale-free:fig}
\end{figure}

\revision{
From Figure~\ref{cost_non-scale-free:fig} we observe that, for the nearly planar graphs (instance two and three), replacing the explicit trace computation by the Hutchinson estimator does not always lead to a substantial reduction in arithmetic cost.
}

For \textit{usroads}, the number of required samples to reach the target relative accuracy $\varepsilon_{\text{rel}}=10^{-3}$
\revision{even exceeds $n$. Consequently, the stochastic approach offers no savings compared to an explicit computation.}
This is different for the slightly larger matrix \textit{fe\_ocean}, where the number of required solves in Hutchinson and therefore also the arithmetic cost is reduced by approximately \revision{a factor of five}, independently of the solver used.
Sparse factorization is particularly efficient for matrices whose underlying graphs are planar; see e.g.\cite{DuffErismanReid2017}.
This is why, for these two examples, using LAMG as a solver is more  expensive than using the sparse $LDL^T$ factorization.

\revision{
Comparing these results to the multilevel Monte Carlo methods visualized in Figure~\ref{cost_MLMC_non-scale-free:fig}, the truncated solver approach still reduces the computational cost, but the gains compared to Hutchinson with $LDL^T$ factorization are only marginal.
By far the lowest cost and runtime is achieved by the Hutch++ method, since the randomized low-rank
approximation is very efficient for planar graphs.
}


Our next two examples are graphs which arise in theoretical chemistry and which are available from the PARSEC data set. PARSEC contains sparse matrices obtained from real-space pseudopotential discretizations of the Kohn–Sham equations, used to model small molecules and silicon quantum dots \cite{cts:94,che-PDFM00}.
We selected the matrices \textit{GaAsH6} and \textit{Si87H76} \revision{(instances one and four)}.
\revision{For these matrices, we observe a significant reduction in the number of required linear solves when replacing the explicit trace computation by the Hutchinson estimator.}
For the larger matrix \textit{Si87H76}, this reduction is even more pronounced than for \textit{GaAsH6}.
This trend is consistent with the behavior observed for the Delaunay triangulations, where the number of required samples decreases with increasing problem size.
The reduction in the number of solves directly results in a substantial decrease in arithmetic cost \revision{and runtime}.
For both matrices, plain Hutchinson reduces the arithmetic cost by \revision{more than} one order of magnitude compared to the explicit trace computation.
Moreover, the choice of solver has a strong impact: combining the Hutchinson estimator with LAMG yields an additional \revision{two orders of magnitude reduction 
for \textit{GaAsH6} and more than four orders of magnitude reduction for \textit{Si87H76}, compared to Hutchinson with sparse $LDL^T$ factorization. The runtimes are also reduced by similar orders of magnitude. 
}

\begin{figure}
\centerline{
\includegraphics[width=0.5\textwidth]{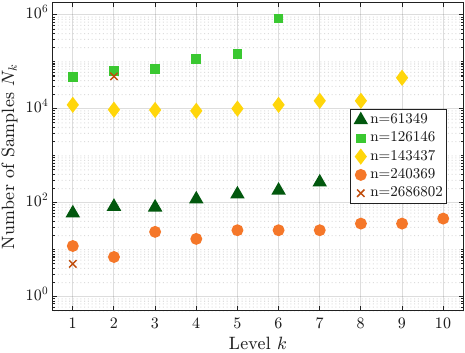}
\includegraphics[width=0.5\textwidth]{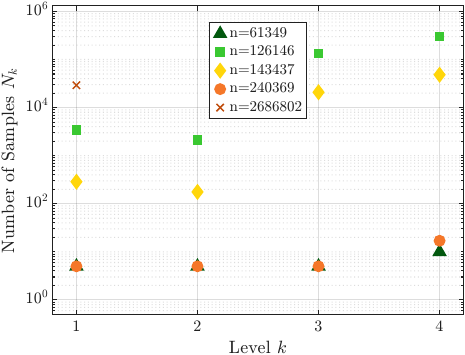}}
\caption{
\revision{
Number of samples per level used in the two multilevel Monte Carlo methods for computing the trace of $L^\dagger$  for the non scale-free graphs.
Left: Multigrid multilevel Monte Carlo.
Right: Truncated solver multilevel Monte Carlo.
}
}
\label{N_MLMC_non-scale-free:fig}
\end{figure}

\revision{
Just like with scale-free graphs, the Hutch++ method yields the highest cost and runtime.
Interestingly, the multilevel Monte Carlo methods now show significantly different behavior.
Multigrid multilevel Monte Carlo has a higher arithmetic cost and runtime compared to plain Hutchinson with LAMG.
This observation is backed by considering the sample distribution over the level visualized in the left plot in Figure~\ref{N_MLMC_non-scale-free:fig}.
The samples are distributed relatively evenly across the levels.
Consequently, a larger fraction of the samples is still being evaluated on the more expensive levels.}
\revision{
For \textit{GaAsH6} the truncated solver multilevel Monte Carlo method reduces the arithmetic cost by a factor of two and the runtime by a factor of six when compared to plain Hutchinson with LAMG.
In contrast, for \textit{Si87H76} the arithmetic cost and runtime increase slightly compared to Hutchinson with LAMG.
Comparing the sample distribution in the right plot of Figure~\ref{N_MLMC_non-scale-free:fig} with the corresponding plot for the scale-free matrices, 
}
indicates that the truncated solver method primarily improves efficiency by redistributing the sampling effort, shifting the majority of samples to levels that can be evaluated cheaply.


Finally, we consider the matrix \textit{Spielman\_k200} (instance five), arising from solving a maximum flow problem on a Chimera graph.
In the interior point method, each Newton step requires solving a linear system whose structure is induced by flow conservation constraints. These constraints lead to a weighted undirected graph where the weights depend on the current iterate of the optimization method \cite{Spielman}.
\revision{For \textit{Spielman\_k200}}, the multigrid multilevel Monte Carlo method proves to be particularly efficient.
The LAMG hierarchy for this matrix consists of only two levels, showing that a single aggregation step results in a very small graph.
As a consequence, the cost of solving linear systems on the coarse level is extremely low, and the multilevel Monte Carlo estimator uses almost all samples on this level.
This leads to a significant reduction in arithmetic cost of approximately two orders of magnitude compared to the plain Hutchinson estimator with LAMG.
\revision{For once, this is improvement is not matched in terms of runtime, and Hutch++ is  fastest. We attribute this execptional situation to  our non-optimized implementations.}
The truncated solver multilevel Monte Carlo method is not able to achieve further cost reduction for this matrix. The reason is that for \textit{Spielman\_k200} LAMG converges in a single cycle.
Therefore, truncation does not provide any cheaper approximations and the truncated solver approach offers no advantage over plain Hutchinson.

\section{Conclusions} \label{conclusions:sec} 

For larger graphs, an explicit computation of the Kirchhoff index is not feasible due to the excessive computational cost.
We investigated two multilevel Monte Carlo enhancements of the classical stochastic Hutchinson estimator.
Both are based on LAMG, an algebraic multigrid method for graph Laplacians. LAMG is used in a twofold manner. It serves as a solver to compute $L^\dagger x$ for a sample $x$ and it provides two ways to obtain a multilevel Monte-Carlo decomposition, namely multigrid and truncated solver multilevel Monte Carlo. We motivated why these enhancements reduce the cost of stochastic trace estimation 
and reported several examples using large graphs coming from applications. They demonstrate the performance gains of the new methods, which typically are in the order of a factor of 3 to 5 \revision{when compared to the plain Hutchinson method as well as its Hutch++ modification}.










\section{Declarations}


\subsection{Conflict of interest}
The authors declared that they have no conflict of interest.
\subsection{Funding}  The authors did not receive support from any organization for the submitted work.
 \subsection{Author contribution} All authors contributed equally to this work.
 \subsection{Acknowledgement} JBS acknowledges the hospitality of University of Wuppertal while being a guest professor there during the academic year 2024/2025.

\bibliography{Kirchhoff-index}

@article {PerssonCortinovisKressner21,
    AUTHOR = {Persson, David and Cortinovis, Alice and Kressner, Daniel},
     TITLE = {Improved variants of the {H}utch++ algorithm for trace
              estimation},
   JOURNAL = {SIAM J. Matrix Anal. Appl.},
  FJOURNAL = {SIAM Journal on Matrix Analysis and Applications},
    VOLUME = {43},
      YEAR = {2022},
    NUMBER = {3},
     PAGES = {1162--1185},
      ISSN = {0895-4798},
   MRCLASS = {65C05 (68W40)},
  MRNUMBER = {4451312},
       DOI = {10.1137/21M1447623},
       URL = {https://doi.org/10.1137/21M1447623},
}

@article{AvronToledo2011,
author = {Avron, Haim and Toledo, Sivan},
title = {Randomized algorithms for estimating the trace of an implicit symmetric positive semi-definite matrix},
year = {2011},
issue_date = {April 2011},
publisher = {Association for Computing Machinery},
address = {New York, NY, USA},
volume = {58},
number = {2},
issn = {0004-5411},
url = {https://doi.org/10.1145/1944345.1944349},
doi = {10.1145/1944345.1944349},
journal = {J. ACM},
month = apr,
articleno = {8},
numpages = {34}
}

@book{DuffErismanReid2017,
    AUTHOR = {Duff, I. S. and Erisman, A. M. and Reid, J. K.},
     TITLE = {Direct Methods for Sparse Matrices},
    SERIES = {Numerical Mathematics and Scientific Computation},
   EDITION = {Second},
 PUBLISHER = {Oxford University Press}, 
 ADDRESS = {Oxford, UK},
      YEAR = {2017},
     PAGES = {xx+429},
      ISBN = {978-0-19-850838-0},
       DOI = {10.1093/acprof:oso/9780198508380.001.0001},
}

@book{Golub2013,
author = {Golub, Gene H. and Van Loan, Charles F.},
title = {Matrix Computations},
publisher = {Johns Hopkins University Press},
year = {2013},
doi = {10.1137/1.9781421407944},
address = {Philadelphia, PA},
edition   = {4}
}

@article{Weissinger53,
author = "Johannes Weissinger",
title = "Verallgemeinerungen des {S}eidelschen {I}terationsverfahrens",
journal = "Z. Angew. Math. Mech.",
fulljournal = "Zeitschrift f{\"u}r Angewandte Mathematik und Mechanik", 
volume = "33",
pages = "155--163", 
year = "1953"
}

@article{Keller65,
author = "Herbert~B. Keller",
title = "On the solution of singular and semidefinite linear systems by
  iteration",
journal = "SIAM J.\ Numer.\ Anal.", 
volume = "2",
pages = "281--290", 
year = "1965"
}

@misc{HSL,
author = "{STFC Rutherford Appleton Laboratory}",
title = "The {HSL} Mathematical Software Library",
url = "https://www.hsl.rl.ac.uk/",
note = "accessed on November 25, 2025"
}

@article {HallmanTroester2022,
    AUTHOR = {Hallman, Eric and Troester, Devon},
     TITLE = {A Multilevel Approach to Stochastic Trace Estimation},
   JOURNAL = {Linear Algebra Appl.},
    VOLUME = {638},
      YEAR = {2022},
     PAGES = {125--149},
       DOI = {10.1016/j.laa.2021.12.010},
       URL = {https://doi.org/10.1016/j.laa.2021.12.010},
}

@article{MultilevelTraceEstimation,
	author = {Frommer, Andreas and Khalil, Mostafa Nasr and Ramirez-Hidalgo, Gustavo},
	title = {A Multilevel Approach to Variance Reduction in the Stochastic Estimation of the Trace of a Matrix},
	journal = {SIAM J. Sci. Comput.},
	volume = {44},
	number = {4},
	pages = {A2536-A2556},
	year = {2022},
	doi = {10.1137/21M1441894},
}

@book{MatrixAnalysis,
	author = {Meyer, Carl D.},
	title = {Matrix Analysis and Applied Linear Algebra},
	publisher = {Society for Industrial and Applied Mathematics},
	year = {2023},
	doi = {10.1137/1.9781611977448},
	address = {Philadelphia, PA},
	edition = {2}
}

@article{TruncatedSolverBali,
	title = {Effective noise reduction techniques for disconnected loops in Lattice {QCD}},
	journal = {Comput. Phys. Commun.},
	volume = {181},
	number = {9},
	pages = {1570-1583},
	year = {2010},
	doi = {10.1016/j.cpc.2010.05.008},
	author = {Gunnar S. Bali and Sara Collins and Andreas Schäfer}
}

@article{LAMG_Report,
	author = {Livne, Oren E. and Brandt, Achi},
	title = {Lean Algebraic Multigrid ({LAMG}): Fast Graph {L}aplacian Linear Solver},
	journal = {SIAM J. Sci. Comput.},
	volume = {34},
	number = {4},
	pages = {B499-B522},
	year = {2012},
	doi = {10.1137/110843563}
}

@MISC{lamg_code, 
	author = {O. E. Livne}, 
	title = {Lean Algebraic Multigrid ({LAMG}) {MATLAB} Software}, 
	year = {2012}, 
	url = {https://code.google.com/archive/p/lamg}, 
	note = {Release 2.1.1} 
}

@book{Brandt2011,
author = {Brandt, Achi and Livne, Oren E.},
title = {Multigrid Techniques},
publisher = {Society for Industrial and Applied Mathematics},
address = {Philadelphia, PA, USA},
year = {2011},
doi = {10.1137/1.9781611970753},
}

@article{Hutchinson,
	author = {M.F. Hutchinson},
	title = {A Stochastic Estimator of the Trace of the Influence Matrix for {L}aplacian Smoothing Splines},
	journal = {Comm. Statist. Simulation Comput.},
	volume = {19},
	number = {2},
	pages = {433--450},
	year = {1990},
	publisher = {Taylor \& Francis},
	doi = {10.1080/03610919008812866},
}

@article {Girard1989,
    AUTHOR = {Girard, Didier A.},
     TITLE = {A Fast ``{M}onte {C}arlo Cross-validation'' Procedure for
              Large Least Squares Problems with Noisy Data},
   JOURNAL = {Numer. Math.},
    VOLUME = {56},
      YEAR = {1989},
    NUMBER = {1},
     PAGES = {1--23},
       DOI = {10.1007/BF01395775},
       URL = {https://doi.org/10.1007/BF01395775},
}

@inbook{Hutch++,
	author = {Raphael A. Meyer and Cameron Musco and Christopher Musco and David P. Woodruff},
	title = {Hutch++: Optimal Stochastic Trace Estimation},
	booktitle = {2021 Symposium on Simplicity in Algorithms (SOSA)},
	pages = {142-155},
	doi = {10.1137/1.9781611976496.16}
}

@software{PerssonCodeHutch++,
  author       = {Alice Cortinovis and
                  David Persson},
  title        = {davpersson/A-Hutch-: v1.0.0},
  month        = apr,
  year         = 2025,
  publisher    = {Zenodo},
  version      = {v1.0.0},
  doi          = {10.5281/zenodo.15149277},
  url          = {https://doi.org/10.5281/zenodo.15149277},
  swhid        = {swh:1:dir:2206820bad4d9534e02207119d529f73d1a830a3
                   ;origin=https://doi.org/10.5281/zenodo.15149276;vi
                   sit=swh:1:snp:d5a7f2a145951d7a83a8370757badd9142a2
                   34a6;anchor=swh:1:rel:3679065dd2422c92e636ac0a6d29
                   6277758fc762;path=davpersson-A-Hutch--2a2309d
                  },
}

@article{social,
	author = {Nadeem, M.F. and Ishfaq, F. and Shabbir, A.},
	title = {On Resistance Distance and {K}irchhoff Index of Cacti Networks},
	journal = {J. Stat. Phys.},
	volume = {191},
	number = {83},
	year = {2024},
	doi = {10.1007/s10955-024-03300-0},
}

@article{RecursiveVarWelford,
	author = {B. P. Welford},
	title = {Note on a Method for Calculating Corrected Sums of Squares and Products},
	journal = {Technometrics},
	volume = {4},
	number = {3},
	pages = {419--420},
	year = {1962},
	publisher = {ASA Website},
	doi = {10.1080/00401706.1962.10490022},
}

@article{Wiener,
	title = {Structural Determination of Paraffin Boiling Points},
	journal = {J. Am. Chem. Soc.},
	volume = {69},
	year = {1947},
	doi = {10.1021/ja01193a005},
	author = {Harry Wiener}
}

@article{KirchhoffCluster,
	title = {The {K}irchhoff Index of Cluster Networks},
	journal = {Electron. Notes Discrete Math.},
	volume = {38},
	pages = {57-62},
	year = {2011},
	issn = {1571-0653},
	doi = {10.1016/j.endm.2011.09.010},
	author = {C. Ara\`{u}z and E. Bendito and \'A. Carmona and A.M. Encinas},
}

@inproceedings{KirchhoffCentrality,
	author = {Huan Li and Zhongzhi Zhang},
	title = {Kirchhoff Index as a Measure of Edge Centrality in Weighted Networks: Nearly Linear Time Algorithms},
	booktitle = {Proceedings of the 2018 Annual ACM-SIAM Symposium on Discrete Algorithms (SODA)},
editor = {Czumaj, Artur},
publisher = {SIAM},
year = {2018},
address = {Philadelphia, PA, USA},
	pages = {2377-2396},
	doi = {10.1137/1.9781611975031.153},
}

@article{Robustness,
	author = {Tizghadam, Ali and Leon-Garcia, A.},
	year = {2010},
	month = {02},
	pages = {39 - 50},
	title = {Autonomic Traffic Engineering for Network Robustness},
	volume = {28},
	journal = {IEEE J. Sel. Areas Commun.},
	doi = {10.1109/JSAC.2010.100105}
}

@article{KirchhoffResistiveDistance,
	title = {Resistance Distance},
	journal = {J. Math. Chem.},
	author = {Klein, D. J. and Randi\'c, M.},
	volume = {12},
	year = {1993},
	doi = {10.1007/BF01164627}
}

@article{KirchhoffIndex,
	title = {On the {K}irchhoff Index of Graphs},
	author = {Kinkar C. Das},
	pages = {531--538},
	volume = {68},
	number = {8-9},
	journal = {Z. Naturforsch. A },
	doi = {doi:10.5560/zna.2013-0031},
	year = {2013}
}

@article{GilesMLMC, 
	title={Multilevel {M}onte {C}arlo methods}, 
	volume={24}, 
	DOI={10.1145/2049662.2049663}, 
	journal={Acta Numer.}, 
	author={Giles, Michael B.},
	year={2015}, 
	pages={1–25}
}

@article{Delaunay3D,
title = {Construction of three-dimensional {D}elaunay triangulations using local transformations},
journal = {Comput. Aided Geom. Des.},
volume = {8},
number = {2},
pages = {123-142},
year = {1991},
issn = {0167-8396},
doi = {https://doi.org/10.1016/0167-8396(91)90038-D},
url = {https://www.sciencedirect.com/science/article/pii/016783969190038D},
author = {Barry Joe}
}

@article{Broido19,
author = {Broido, Anna and Clauset, Aaron},
year = {2019},
month = {03},
pages = {},
title = {Scale-free networks are rare},
volume = {10},
journal = {Nat Commun},
doi = {10.1038/s41467-019-08746-5}
}

@inproceedings{EmailEnron,
author = {Leskovec, Jure and Kleinberg, Jon and Faloutsos, Christos},
year = {2005},
month = {08},
pages = {},
title = {Graphs over Time: Densification Laws, Shrinking Diameters and Possible Explanations},
journal = {Proceedings of the ACM SIGKDD International Conference on Knowledge Discovery and Data Mining},
doi = {10.1145/1081870.1081893}
}

@inproceedings{askubuntu,
author = {Paranjape, Ashwin and Benson, Austin R. and Leskovec, Jure},
title = {Motifs in Temporal Networks},
year = {2017},
isbn = {9781450346757},
publisher = {Association for Computing Machinery},
address = {New York, NY, USA},
doi = {10.1145/3018661.3018731},
booktitle = {Proceedings of the Tenth ACM International Conference on Web Search and Data Mining},
pages = {601–610},
numpages = {10},
location = {Cambridge, United Kingdom},
series = {WSDM '17}
}

@inproceedings{BoVWFI,
  author = "Paolo Boldi and Sebastiano Vigna",
  title = "The {W}eb{G}raph Framework {I}: {C}ompression Techniques",
  year = 2004,
  booktitle = "Proc. of the Thirteenth International World Wide Web Conference (WWW 2004)",
  address = "Manhattan, USA",
  pages = "595--601",
  publisher = "ACM Press"
}

@inproceedings{BRSLLP,
  author = "Paolo Boldi and Marco Rosa and Massimo Santini and Sebastiano Vigna",
  title = "Layered Label Propagation: A MultiResolution Coordinate-Free Ordering for Compressing Social Networks",
  booktitle = "Proceedings of the 20th international conference on World Wide Web",
  publisher = "ACM Press",
  address = "New York, USA",
  year = 2011,
  pages = "587--596"
}

@article{kmnist,
   title={Multiway p-spectral graph cuts on {G}rassmann manifolds},
   volume={111},
   ISSN={1573-0565},
   url={http://dx.doi.org/10.1007/s10994-021-06108-1},
   DOI={10.1007/s10994-021-06108-1},
   number={2},
   journal={Mach. Learn.},
   publisher={Springer Science and Business Media LLC},
   author={Pasadakis, Dimosthenis and Alappat, Christie Louis and Schenk, Olaf and Wellein, Gerhard},
   year={2021},
   month=nov, 
   pages={791–829}
}

@misc{internet,
author = {Vladimir Batagelj and Andrej Mrvar},
title = {Pajek datasets},
year = {2006},
howpublished= {\url{http://vlado.fmf.uni-lj.si/pub/networks/data/}} 
}

@article{usroads,
author = {David F. Gleich and Art B. Owen},
title = {Moment-Based Estimation of Stochastic {K}ronecker Graph Parameters},
volume = {8},
journal = {Internet Math.},
number = {3},
publisher = {A K Peters, Ltd.},
pages = {232 -- 256},
year = {2012},
}

@article{feocean,
author = {Soper, A. and Walshaw, C. and Cross, M.},
title = {A Combined Evolutionary Search and Multilevel Optimisation Approach to Graph-Partitioning},
journal = {Journal of Global Optimization},
volume = {29},
pages = {225 -- 241},
year = {2004},
doi = {10.1023/B:JOGO.0000042115.44455.f3},
}

@Article{cts:94,
  author =	 {J. R. Chelikowsky and N. Troullier and Y. Saad},
  title =	 {Finite-difference-pseudopotential method: Electronic
                  structure calculations without a basis},
  journal =	 {Phys. Rev. Lett.},
  year =	 1994,
  volume =	 72,
  pages =	 {1240-1243}
}

@Article{che-PDFM00,
  author =	 {J.R. Chelikowsky},
  title =	 {The Pseudopotential-Density Functional Method
                  Applied to Nanostructures},
  journal =	 {J. Phys. D: Appl. Phys.},
  year =	 2000,
  volume =	 33,
  pages =	 {R33--R50}
}

@misc{Spielman,
author = {Yuan Gao and Rasmus Kyng and Daniel Spielman},
title = {FlowIPM22: Laplacians from Newton-Steps of Maxflow Short-step IPM on Chimera Graphs},
year = {2022},
howpublished= {\url{https://www.spe.org/web/csp/datasets/set02.htm}} 
}

\end{document}